\documentclass[11pt]{article}
\usepackage[margin=1in]{geometry}
\usepackage{mathtools,amssymb,graphicx,booktabs}

\usepackage{amsthm,authblk}

\usepackage[hidelinks]{hyperref}
\theoremstyle{plain}
\newtheorem{theorem}{Theorem}[section]
\newtheorem{lemma}[theorem]{Lemma}
\theoremstyle{remark}
\newtheorem{remark}{Remark}[section]
\numberwithin{equation}{section}
\newcommand{\bu}{\boldsymbol{u}}

\newcommand{\dual}[3]{\langle #1,#2\rangle_{#3}}

\hypersetup{
  pdftitle={Optimal Error Estimates for a Robin--Robin Partitioned Method
with an Auxiliary Interface Variable in Fluid--Structure Interaction},
  pdfauthor={Wenlong He, Thomas Wick, Xiaohe Yue, Haibiao Zheng}
}
\title{Optimal Error Estimates for a Robin--Robin Partitioned Method
with an Auxiliary Interface Variable in Fluid--Structure Interaction}

\author[1]{Wenlong He}
\author[2]{Thomas Wick}
\author[3,2]{Xiaohe Yue\thanks{Corresponding author: \texttt{yuexiaohe666@gmail.com}.}}
\author[4]{Haibiao Zheng}
\affil[1]{Faculty of Science and Technology, Beijing Normal-Hong Kong Baptist University, Zhuhai 519087, China}
\affil[2]{Institute of Applied Mathematics, Leibniz University Hannover, Welfengarten 1, 30167 Hannover, Germany}
\affil[3]{School of Mathematical Sciences, East China Normal University, Shanghai 200241, China}
\affil[4]{School of Mathematical Sciences, Ministry of Education Key Laboratory of Mathematics and Engineering Applications, Shanghai Key Laboratory of PMMP, East China Normal University, Shanghai 200241, China}
\date{}

\begin{document}
\maketitle

\begin{abstract}
For partitioned methods coupling an incompressible fluid to a thick elastic structure, controlling the interface traction error is a major difficulty in proving optimal temporal convergence. We introduce an auxiliary interface variable \(\theta\) to transfer Robin data and derive its update from the discrete Robin conditions. This yields a partitioned finite element method without interface subiterations for nonlinear fluid--structure interaction on moving domains. For the linear problem on fixed domains, we use the update for \(\theta\) to prove unconditional energy stability for any fixed Robin parameter \(L>0\). The update expresses the discrete velocity mismatch at the interface in terms of the time increment of \(\theta\). We use this identity together with a coupled Ritz projection to control the accumulation of interface splitting errors. With finite elements of degree \(k+1\) for velocity and displacement and degree \(k\) for pressure, the spatial \(H^1\) errors of the fluid velocity and structural displacement attain the optimal order \(O(\tau+h^{k+1})\). Under additional assumptions, we obtain the same error bound for the fluid pressure in the discrete space--time \(L^2\) norm. A manufactured-solution test examines the convergence rates. For the Turek--Hron FSI3 benchmark, we compare the computed periodic tip displacements and oscillation frequency with reference values.
\end{abstract}



\section{Introduction}
\label{sec:introduction}

Fluid--structure interaction (FSI) arises in a wide range of applications, including the aeroelastic response of aircraft wings, the interaction between blood flow and arterial walls, and the deformation of flexible vegetation in flowing water \cite{Farhat1998,Canic2006,Wong2020}. In an FSI problem, fluid traction drives the deformation of an elastic structure, whose motion in turn changes the domain occupied by the fluid. At the fluid--structure interface, the fluid and structure satisfy continuity of velocity and balance of traction. A numerical discretization must therefore account for the motion of the fluid domain and preserve the transfer of momentum between the two subproblems. Finite element approximations of linear FSI problems were studied in \cite{Du2004}. Finite element formulations for moving domains in arbitrary Lagrangian--Eulerian (ALE) and fully Eulerian coordinates were considered in \cite{RichterWick2010}.

Numerical methods for FSI are commonly divided into monolithic and partitioned methods. Monolithic methods solve the fluid and structure equations in a single discrete system and generally have favorable stability properties. Preconditioning and parallel computing techniques
are often used to solve the resulting large linear systems efficiently \cite{RichterWick2010,Gee2011,FailerRichter2020,TurekEtAl2010}. Partitioned methods exchange data across the interface and allow existing fluid and structure solvers to be used separately. The resulting interface splitting error, however, makes their convergence analysis challenging
\cite{FernandezMullaert2016,SeboldtBukac2021,BurmanDurstGuzman2022, BurmanEtAl2022,BurmanEtAl2025}. For light structures, the added-mass effect can also destabilize explicit Dirichlet--Neumann schemes \cite{Causin2005,Forster2007}. The design of partitioned schemes that combine computational efficiency, stability, and accuracy thus remains an important problem in the numerical treatment of FSI.

Robin-type partitioned methods exchange interface data through linear combinations of velocity and traction and have been widely used for FSI problems \cite{Badia2008,Badia2009,BurmanFernandez2009,BurmanFernandez2014, FernandezMullaertVidrascu2015,FernandezMullaert2016}. For the interaction between a fluid and a thin structure, first-order temporal error estimates have been obtained without interface
subiterations. Buka\v{c} and Muha studied a kinematically coupled scheme for a linear fluid--thin-structure problem and proved that the scheme achieves first-order convergence in time when $\beta=1$ \cite{BukacMuha2016}. Li et al. introduced a coupled nonstationary Ritz
projection satisfying the interface constraint and obtained optimal error estimates for the fluid velocity, structural displacement, and interface velocity in their respective $L^2$ norms \cite{LiEtAl2024}.

For a thick structure, the structural equations are posed throughout the solid domain. The pairing of velocity and traction on the interface must therefore be controlled using energy estimates in the bulk.
Partitioned algorithms for such problems have been developed using operator splitting, added-mass stabilization, and adaptive time stepping \cite{BukacEtAl2014,Banks2014,BukacEtAl2023}.
Seboldt and Buka\v{c} imposed generalized Robin conditions in both the fluid and structure subproblems, proved unconditional stability, and obtained a temporal error bound of $O(\tau^{1/2})$, where $\tau$ denotes the time step \cite{SeboldtBukac2021}. Burman, Durst, and Guzm\'an also obtained a half-order temporal error estimate for a Robin--Robin time-splitting scheme \cite{BurmanDurstGuzman2022}. In a subsequent fully discrete analysis, Burman et al.\ treated the fluid traction at the interface in a variationally consistent manner. They established unconditional stability and, for a fixed final time, an $O(\tau^{1/2}+h)$ error estimate in the natural energy norm, where $h$ denotes the mesh size \cite{BurmanEtAl2022}. More recently, Burman et al.\ extended the method to a nonlinear moving-domain setting and proved energy stability. For the linear problem, they improved the temporal error bound to $O\!\left(\tau\sqrt{1+\log(1/\tau)}\right)$ \cite{BurmanEtAl2025}. The choice of Robin parameters and its effect on the stability and accuracy of partitioned schemes have also been studied
\cite{GiganteVergaraStability2021,GiganteVergaraParameters2021}. In our previous work, the Robin data for both subproblems were taken from the preceding time level, allowing the fluid and structure subproblems to be solved in parallel within each time step. For the linearized model, we proved an $O(\tau^{1/2})$ temporal consistency error bound for this explicit interface treatment \cite{GuoEtAlJCP}.

These results motivate the following questions for FSI problems involving thick structures.

\medskip
\noindent\textbf{Q1.}
How can the discrete Robin conditions be used to control the interface traction terms
in the error analysis of a Robin--Robin scheme without interface subiterations?

\medskip
\noindent\textbf{Q2.}
For the linear problem on fixed domains, is the scheme unconditionally energy stable
for every fixed Robin parameter $L>0$, without a CFL restriction linking $\tau$ and $h$?

\medskip
\noindent\textbf{Q3.}
Can one obtain first-order temporal and optimal spatial error estimates for the fluid velocity
and structural displacement in their energy norms, together with a separate estimate
for the fluid pressure in the discrete space--time $L^2$ norm?

To address these questions, we introduce an auxiliary interface variable $\theta$
whose update follows from the two discrete Robin conditions. Each backward Euler
step requires one fluid solve followed by one structure solve and an update of
$\theta$. For the linear problem on fixed domains, this update converts the
interface work into a discrete energy increment, yielding unconditional energy
stability for every fixed $L>0$. We also use the update, together with a coupled
Ritz projection satisfying the kinematic interface condition
\cite{BurmanLiTang2025}, to control the accumulated interface splitting error.
We obtain $O(\tau+h^{k+1})$ error estimates for the fluid velocity and structural
displacement in their energy norms and, under additional assumptions, for the
fluid pressure in the discrete space--time $L^2$ norm.

The remainder of this paper is organized as follows. Sections~2 and~3 present the nonlinear FSI model on moving domains and the fully discrete Robin--Robin partitioned scheme. Section~4 establishes stability and error estimates for the linear problem on fixed domains, and Section~5 reports numerical results for a manufactured solution and the Turek--Hron FSI3 benchmark.

\section{Mathematical model}
\label{sec:moving-fsi}

\subsection{The coupled problem on a moving domain}

Let $\Omega\subset\mathbb R^d$, $d = 2, 3$, be a bounded Lipschitz domain occupied by an incompressible Newtonian fluid and an elastic structure. At time $t\in[0, T]$, the two media occupy $\Omega_f(t)$ and $\Omega_s(t)$, with common interface $\Gamma(t)$. Their reference domains are denoted by $\widehat{\Omega}_f$ and $\widehat{\Omega}_s$, and their reference interface by $\widehat{\Gamma}$. A hat indicates a field or a differential operator in reference coordinates. If $v$ is defined on $\Omega_i(t)$, its pullback is $\widehat{v}(\hat{\boldsymbol{x}}, t) = v(\widehat{\boldsymbol{T}}_i(\hat{\boldsymbol{x}}, t), t)$, where
\begin{equation}
    \boldsymbol{x}
      = \widehat{\boldsymbol{T}}_i(\hat{\boldsymbol{x}},t)
       = \hat{\boldsymbol{x}}
         + \widehat{\boldsymbol{\eta}}_i(\hat{\boldsymbol{x}},t),\qquad
    \widehat{\boldsymbol{F}}_i
      = \widehat{\nabla}\widehat{\boldsymbol{T}}_i,\qquad
    \widehat{J}_i = \det\bigl(\widehat{\boldsymbol{F}}_i\bigr),
    \qquad i\in\{f,s\}.
  \label{eq:moving-maps}
\end{equation}
The solid map is determined by the material displacement $\widehat{\boldsymbol{\eta}}_s$. The fluid arbitrary Lagrangian--Eulerian (ALE) map extends its trace into $\widehat{\Omega}_f$, with $\widehat{\boldsymbol{\eta}}_f = \widehat{\boldsymbol{\eta}}_s$ on $\widehat{\Gamma}$ and $\widehat{\boldsymbol{\eta}}_f =0$ on the fixed exterior boundary. We assume the maps are sufficiently regular and invertible with $\widehat{J}_i > 0$. Moreover, for any integer \(\gamma\geq 0\) and any function \(v\), let \(\partial_{t}^{\gamma}v\) denote the \(\gamma\)-th time derivative of \(v\).

Let $\boldsymbol{u}_f$ and $p_f$ denote the fluid velocity and pressure. The mesh velocity is $\boldsymbol{\omega}_f = \widehat{\boldsymbol{\omega}}_f\circ\widehat{\boldsymbol{T}}_f^{-1}$ with $\widehat{\boldsymbol{\omega}}_f = \partial_t\widehat{\boldsymbol{\eta}}_f$. For a spatial field $\boldsymbol{v}$, we write $\partial_t^A\boldsymbol{v} = (\partial_t\widehat{\boldsymbol{v}})\circ\widehat{\boldsymbol{T}}_f^{-1}$, where the derivative on the right is taken at fixed $\hat{\boldsymbol{x}}$. In $\Omega_f(t)$ the Navier--Stokes equations read
\begin{equation}
\begin{aligned}
 \rho_f\bigl[\partial_t^A\boldsymbol u_f+
       ((\boldsymbol u_f-\boldsymbol{\omega}_f)\cdot\nabla)\boldsymbol u_f\bigr]
       -\nabla\cdot\boldsymbol\sigma_f = \boldsymbol f_f,\quad
 \nabla\cdot\boldsymbol u_f=0.
 \end{aligned}
\label{eq:moving-fluid}    
\end{equation}
Here $\rho_f$ is the fluid density, $\boldsymbol f_f$ the prescribed body force term, and $\boldsymbol\sigma_f=2\mu_f D(\boldsymbol u_f)-p_f I$ the Cauchy stress, with dynamic viscosity $\mu_f$ and $D(\boldsymbol v)=(\nabla\boldsymbol v+(\nabla\boldsymbol v)^{\mathsf T})/2$.

In $\widehat{\Omega}_s$ the material displacement and velocity satisfy
\begin{equation}
 \partial_t\widehat{\boldsymbol\eta}_s = \widehat{\boldsymbol\xi}_s,\qquad
 \rho_s\partial_t\widehat{\boldsymbol\xi}_s
 -\widehat{\nabla}\cdot\widehat P_s = \widehat{\boldsymbol f}_s.
 \label{eq:moving-solid}
\end{equation}
The density $\rho_s$ and force $\widehat{\boldsymbol{f}}_s$ are measured in the reference configuration. The Saint Venant--Kirchhoff law with Lam\'e coefficients $\lambda_s,~\mu_s$ gives the nominal stress in terms of the Green--Lagrange strain,
\[
 \widehat{\boldsymbol{P}}_s=\widehat{\boldsymbol{F}}_s\bigl(2\mu_s\widehat{\boldsymbol{E}}_s+ \lambda_s\operatorname{tr}(\widehat{\boldsymbol{E}}_s)I\bigr), \qquad
 \widehat{\boldsymbol{E}}_s=\frac12(\widehat{\boldsymbol{F}}_s^{\mathsf T}\widehat{\boldsymbol{F}}_s-I).
\]

The fluid and solid satisfy continuity of velocity on the current interface and balance of traction on the reference interface,
\begin{equation}
  \boldsymbol u_f =\widehat{\boldsymbol\xi}_s\circ\widehat{\boldsymbol T}_s^{-1} \ 
                       \text{on }\Gamma(t),\quad
  \widehat{\boldsymbol{P}}_f\widehat{\boldsymbol n}_f = -\widehat P_s\widehat{\boldsymbol n}_s \ 
                       \text{on }\widehat{\Gamma}.
\label{eq:fsi_interface}
\end{equation}
Here, $\widehat{\boldsymbol{P}}_f=\widehat{J}_f(\boldsymbol\sigma_f\circ\widehat{\boldsymbol{T}}_f)\widehat{\boldsymbol{F}}_f^{-\mathsf T}$ is the first Piola--Kirchhoff stress of the fluid on the reference domain.

The outward reference normals satisfy $\widehat{\boldsymbol n}_f=-\widehat{\boldsymbol n}_s$ on $\widehat{\Gamma}$. We take homogeneous Dirichlet data for the fluid velocity and solid displacement on their exterior boundaries. At $t = 0$, we prescribe $(\widehat{\boldsymbol u}_f,\widehat{\boldsymbol\eta}_s,\widehat{\boldsymbol\xi}_s)=(\widehat{\boldsymbol u}_0,
\widehat{\boldsymbol\eta}_0,\widehat{\boldsymbol\xi}_0)$, with initial data compatible with incompressibility and the boundary and interface conditions.

\subsection{Variational formulation}

To formulate the coupled variational formulation for FSI problems on the moving domain, we introduce the following function spaces. With $\Sigma_f(t) = \partial\Omega_f(t)\setminus\Gamma(t)$ and $\widehat\Sigma_s= \partial\widehat\Omega_s \setminus\widehat{\Gamma}$, set
\begin{equation*}
 \begin{aligned}
 &\boldsymbol{V}_f(t) = \{\boldsymbol v_f\in H^1(\Omega_f(t))^d: \boldsymbol v_f=0\text{ on }\Sigma_f(t)\},\ 
 Q_f(t) = L^2(\Omega_f(t)),\\
 &\widehat{\boldsymbol{V}}_s = \{\widehat{\boldsymbol{v}}_s\in H^1(\widehat\Omega_s)^d: \widehat{\boldsymbol{v}}_s=0\text{ on }\widehat\Sigma_s\}.
 \end{aligned}
\end{equation*}
Subscripts on inner products indicate the domain of integration, and $\langle\cdot,\cdot\rangle_B$ denotes boundary pairing on $B$. 
Given the initial and boundary data, seek
$(\boldsymbol u_f,p_f,\widehat{\boldsymbol\eta}_s,
\widehat{\boldsymbol\xi}_s)
\in \boldsymbol V_f(t)\times Q_f(t)\times
\widehat{\boldsymbol V}_s\times\widehat{\boldsymbol V}_s$
satisfying the interface conditions~\eqref{eq:fsi_interface}.
For almost every $t$, the following equations hold for all
$\boldsymbol v_f\in\boldsymbol V_f(t)$, $q_f\in Q_f(t)$, and
$\widehat{\boldsymbol v}_s,\widehat{\boldsymbol\zeta}_s
\in\widehat{\boldsymbol V}_s$:
\begin{equation}
\begin{aligned}
&\rho_f\Bigl[
  (\partial_t^A\boldsymbol{u}_f,\boldsymbol{v}_f)_{\Omega_f(t)}
  + \bigl(((\boldsymbol{u}_f-\boldsymbol{\omega}_f)\cdot\nabla)
          \boldsymbol{u}_f,\boldsymbol{v}_f\bigr)_{\Omega_f(t)}
  \Bigr] \\
&\quad + (2\mu_f D(\boldsymbol{u}_f),D(\boldsymbol{v}_f))_{\Omega_f(t)}
       - (p_f,\nabla\cdot\boldsymbol{v}_f)_{\Omega_f(t)}
       + (\nabla\cdot\boldsymbol{u}_f,q_f)_{\Omega_f(t)}
       \\
&\quad = (\boldsymbol{f}_f,\boldsymbol{v}_f)_{\Omega_f(t)}
       + \langle \boldsymbol{\sigma}_f\boldsymbol{n}_f,
                  \boldsymbol{v}_f\rangle_{\Gamma(t)}, \\
&(\partial_t\widehat{\boldsymbol{\eta}}_s
  - \widehat{\boldsymbol{\xi}}_s,\widehat{\boldsymbol{\zeta}}_s)_{\widehat{\Omega}_s}
  = 0,\\
&\rho_s(\partial_t\widehat{\boldsymbol{\xi}}_s,
        \widehat{\boldsymbol{v}}_s)_{\widehat{\Omega}_s}
  + (\widehat{P}_s,
     \widehat{\nabla}\widehat{\boldsymbol{v}}_s)_{\widehat{\Omega}_s}
      = (\widehat{\boldsymbol{f}}_s,
          \widehat{\boldsymbol{v}}_s)_{\widehat{\Omega}_s}
       + \langle \widehat{P}_s\widehat{\boldsymbol{n}}_s,
                  \widehat{\boldsymbol{v}}_s\rangle_{\widehat{\Gamma}}.
\end{aligned}
\label{eq:moving-weak}
\end{equation}
The two momentum equations admit independent test functions.
When their traces satisfy
$\boldsymbol v_f\circ\widehat{\boldsymbol T}_f
=\widehat{\boldsymbol v}_s$ on $\widehat\Gamma$,
pulling the fluid traction integral back to $\widehat\Gamma$
and using traction balance gives
$$
 \langle\boldsymbol\sigma_f\boldsymbol n_f, \boldsymbol{v}_f\rangle_{\Gamma(t)}
 +\langle\widehat{\boldsymbol{P}}_s\widehat{\boldsymbol n}_s, \widehat{\boldsymbol{v}}_s\rangle_{\widehat{\Gamma}}
 =\langle\widehat{\boldsymbol{P}}_f\widehat{\boldsymbol n}_f + \widehat{\boldsymbol{P}}_s\widehat{\boldsymbol n}_s, \widehat{\boldsymbol{v}}_s\rangle_{\widehat{\Gamma}}=0 .
$$

\begin{remark}[Reference fluid equations]
Using the ALE map, we can write the fluid equations~\eqref{eq:moving-fluid}
on the reference domain $\widehat{\Omega}_f$ as follows:
\begin{equation}
 \begin{aligned}
 \rho_f\widehat{J}_f\bigl[\partial_t\widehat{\boldsymbol u}_f 
 + \bigl((\widehat{\boldsymbol{F}}_f^{-1}(\widehat{\boldsymbol u}_f - \widehat{\boldsymbol\omega}_f))\cdot\widehat{\nabla}\bigr)\widehat{\boldsymbol{u}}_f\bigr]
      -\widehat{\nabla}\cdot\widehat{\boldsymbol{P}}_f &=\widehat J_f\widehat{\boldsymbol f}_f,\\
 \widehat{\nabla}\cdot(\widehat{J}_f\widehat{\boldsymbol{F}}_f^{-1}\widehat{\boldsymbol{u}}_f)&=0.
 \end{aligned}
 \label{eq:reference-ns}
\end{equation}
The pullback of the Cauchy stress to the reference domain is
\[
 \boldsymbol\sigma_f\circ\widehat{\boldsymbol T}_f
 =\mu_f\bigl[
      (\widehat\nabla\widehat{\boldsymbol u}_f)\widehat{\boldsymbol F}_f^{-1}
     +\widehat{\boldsymbol F}_f^{-\mathsf T}
        (\widehat\nabla\widehat{\boldsymbol u}_f)^{\mathsf T}\bigr]
      -\widehat p_f I .
\]
Let $\mathrm d\hat a$ and $\mathrm da$ denote the surface measures on
$\widehat\Gamma$ and $\Gamma(t)$, respectively. For the nominal fluid
stress $\widehat{\boldsymbol P}_f$ defined in Section~2.1, Nanson's
formula gives, at
$\boldsymbol x=\widehat{\boldsymbol T}_f(\hat{\boldsymbol x},t)$,
\begin{equation}
 \widehat{\boldsymbol P}_f\widehat{\boldsymbol n}_f
  =\bigl|\widehat J_f\widehat{\boldsymbol F}_f^{-\mathsf T}
             \widehat{\boldsymbol n}_f\bigr|\,
    (\boldsymbol\sigma_f\boldsymbol n_f)\circ\widehat{\boldsymbol T}_f .
 \label{eq:fluid-tractions}
\end{equation}
The factor multiplying the Cauchy traction is the ratio $\mathrm da/\mathrm d\hat a$.
Thus $\widehat{\boldsymbol P}_f\widehat{\boldsymbol n}_f\,\mathrm d\hat a$
and $\boldsymbol\sigma_f\boldsymbol n_f\,\mathrm da$ give the same force on corresponding surface elements.
For the ALE formulation and the dynamic interface condition, see
Richter~\cite[Sections~2.5.2 and~3.1.2]{Richter2017FSI}.
\end{remark} 

\section{Numerical scheme}
\label{sec:scheme}

In this section, we construct a Robin--Robin partitioned scheme for
the nonlinear FSI problem of Section~\ref{sec:moving-fsi} and derive
the update for an auxiliary interface variable from the discrete
Robin conditions.

\subsection{Robin transmission conditions}

Let $L>0$ be a positive constant. On the interface the fluid and solid maps coincide. Combining the velocity and traction conditions in~\eqref{eq:fsi_interface} gives the following Robin conditions for the fluid and structure, respectively, 
\begin{equation}
\begin{aligned}
 L\boldsymbol u_f+(\widehat{\boldsymbol P}_f\widehat{\boldsymbol n}_f)\circ\widehat{\boldsymbol T}_f^{-1}
 &=\bigl(L\widehat{\boldsymbol\xi}_s- \widehat{\boldsymbol P}_s\widehat{\boldsymbol n}_s\bigr)\circ\widehat{\boldsymbol T}_s^{-1}&&\text{on }\Gamma(t),\\
 L\widehat{\boldsymbol\xi}_s+
 \widehat{\boldsymbol P}_s\widehat{\boldsymbol n}_s&=L(\boldsymbol u_f\circ\widehat{\boldsymbol T}_f)
       -\widehat{\boldsymbol P}_f\widehat{\boldsymbol n}_f&&\text{on }\widehat\Gamma .
\end{aligned}
\label{eq:robin-mixed}
\end{equation}
In the fluid condition, the nominal traction in \eqref{eq:fluid-tractions} is evaluated on the current interface by composition with $\widehat{\boldsymbol T}_f^{-1}$. To see the equivalence, compose the fluid condition with $\widehat{\boldsymbol T}_f$ and bring all terms in each condition to the left. Adding the two equations gives traction balance, while subtracting them gives $2L(\widehat{\boldsymbol u}_f-
\widehat{\boldsymbol\xi}_s)=0$ on $\widehat\Gamma$.

To simplify the process of exchanged data across the interface, we introduce an auxiliary interface variable $\widehat{\boldsymbol{\theta}}$ defined on $\widehat{\Gamma}$:
\begin{equation}
 \widehat{\boldsymbol\theta}
 =L\widehat{\boldsymbol\xi}_s-
      \widehat{\boldsymbol P}_s\widehat{\boldsymbol n}_s
 =L\widehat{\boldsymbol u}_f+
      \widehat{\boldsymbol P}_f\widehat{\boldsymbol n}_f .
 \label{eq:theta-definition}
\end{equation}
Substitution \eqref{eq:theta-definition} into \eqref{eq:robin-mixed} yields
\begin{equation}
\begin{aligned}
 L\boldsymbol u_f+(\widehat{\boldsymbol P}_f\widehat{\boldsymbol n}_f)\circ\widehat{\boldsymbol T}_f^{-1}
 &=\widehat{\boldsymbol\theta}\circ\widehat{\boldsymbol T}_f^{-1}
       &&\text{on }\Gamma(t),\\
 L\widehat{\boldsymbol\xi}_s+
 \widehat{\boldsymbol P}_s\widehat{\boldsymbol n}_s
 &=2L(\boldsymbol u_f\circ\widehat{\boldsymbol T}_f)
       -\widehat{\boldsymbol\theta}
       &&\text{on }\widehat\Gamma .
\end{aligned}
\label{eq:robin-theta}
\end{equation}
At the continuous level, the two subproblems remain coupled because
the fluid Robin datum depends on the structural velocity and traction,
while the structure Robin datum involves the fluid velocity at the same time.

\subsection{Fully discrete numerical scheme}
\label{sec:rr-fully-discrete}

To decouple the subproblems, we use the previous interface datum
$\widehat{\boldsymbol\theta}^{n}$ in the fluid step. The resulting
fluid velocity then supplies the Robin datum for the structure step.
Let $t_n=n\tau$, where $\tau=T/N$ and $0\le n\le N$. Let $\widehat{\boldsymbol T}_f^n$ denote the ALE map at time level $n$, and set
$\Omega_f^n=\widehat{\boldsymbol T}_f^n(\widehat\Omega_f)$ and
$\Gamma^n=\widehat{\boldsymbol T}_f^n(\widehat\Gamma)$.
For a field on the solid reference domain, set $d_\tau z^{n+1}=(z^{n+1}-z^n)/\tau$. The fluid velocities at $t_n$ and
$t_{n+1}$ are defined on different domains. Their ALE backward
difference on $\Omega_f^{n+1}$ is
\begin{equation}
 D_\tau^A\boldsymbol u_f^{n+1}(\boldsymbol x)
 =\frac{\boldsymbol u_f^{n+1}(\boldsymbol x)
       -\boldsymbol u_f^n\!\left(
       \widehat{\boldsymbol{T}}_f^n\big((\widehat{\boldsymbol{T}}_f^{n+1})^{-1}(\boldsymbol x)\big)\right)}{\tau}.
 \label{eq:rr-backward-euler}
\end{equation}
Thus the two velocities are compared at the same reference point.

Next we discretize the Robin conditions \eqref{eq:robin-theta} as follows,
\begin{equation}
\begin{aligned}
 L\boldsymbol u_f^{n+1} + (\widehat{\boldsymbol P}_f^{n+1}\widehat{\boldsymbol n}_f)\circ(\widehat{\boldsymbol T}_f^{n+1})^{-1}
 &=\widehat{\boldsymbol\theta}^{n}\circ(\widehat{\boldsymbol{T}}_f^{n+1})^{-1} &&\text{on }\Gamma^{n+1},\\
 L\widehat{\boldsymbol\xi}_s^{n+1} + \widehat{\boldsymbol P}_s^{n+1}\widehat{\boldsymbol n}_s
 &=2L(\boldsymbol u_f^{n+1}\circ\widehat{\boldsymbol{T}}_f^{n+1})
       -\widehat{\boldsymbol\theta}^{n}
       &&\text{on }\widehat\Gamma .
\end{aligned}
\label{eq:robin-theta_discrete}
\end{equation}
Using the solid-side definition $\widehat{\boldsymbol\theta}^{n+1}
=L\widehat{\boldsymbol\xi}_s^{n+1}-\widehat{\boldsymbol P}_s^{n+1}\widehat{\boldsymbol n}_s$
from \eqref{eq:theta-definition}, the second condition gives
\begin{equation}
 \widehat{\boldsymbol\theta}^{n+1}
 =\widehat{\boldsymbol\theta}^n+
   2L\bigl(\widehat{\boldsymbol\xi}_s^{n+1}
              -\boldsymbol u_f^{n+1}\circ \widehat{\boldsymbol{T}}_f^{n+1}\bigr)
 \qquad\text{on }\widehat\Gamma .
 \label{eq:rr-interface-time}
\end{equation}

Let $\widehat{\mathcal T}_{f,h}$ and $\widehat{\mathcal T}_{s,h}$ be
shape-regular triangulations of the reference domains, matching on the interface mesh $\widehat{\mathcal T}_{\Gamma,h}$. At time $t_n$ the ALE map $\widehat{\boldsymbol{T}}_h^n$ carries the reference fluid mesh onto $\mathcal T_{f,h}^n=\widehat{\boldsymbol{T}}_h^n(\widehat{\mathcal T}_{f,h})$. We denote the resulting fluid domain by $\Omega_{f,h}^n$ and its interface by $\Gamma_h^n=\widehat{\boldsymbol{T}}_h^n(\widehat\Gamma)$. The solid mesh remains on $\widehat\Omega_s$.

Let \(k\geq1\). On each element or interface facet $K$, $\mathbb P_k(K)$ denotes polynomials of total degree at most $k$ in local reference coordinates, mapped to $K$ by its element map. With $\Sigma_{f,h}^n=\partial\Omega_{f,h}^n\setminus\Gamma_h^n$ and
$\widehat\Sigma_s=\partial\widehat\Omega_s\setminus\widehat\Gamma$, the finite element spaces are
\begin{equation}
\begin{aligned}
 \boldsymbol V_{f,h}^n
   &=\{\boldsymbol v_f\in C^0(\overline{\Omega_{f,h}^n})^d:
      \boldsymbol v_f|_K\in\mathbb P_{k+1}(K)^d\ \forall K\in\mathcal T_{f,h}^n,\ 
      \boldsymbol v_f|_{\Sigma_{f,h}^n}=0\},\\
 Q_{f,h}^n
   &=\{q_f\in C^0(\overline{\Omega_{f,h}^n}):
      q_f|_K\in\mathbb P_{k}(K)\ \forall K\in\mathcal T_{f,h}^n\},\\
 \widehat{\boldsymbol V}_{s,h}
   &=\{\widehat{\boldsymbol v}_s\in C^0(\overline{\widehat\Omega_s})^d:
      \widehat{\boldsymbol v}_s|_K\in\mathbb P_{k+1}(K)^d\
      \forall K\in\widehat{\mathcal T}_{s,h},\
      \widehat{\boldsymbol v}_s|_{\widehat\Sigma_s}=0\},\\
 \widehat{\boldsymbol\Lambda}_h
   &=\{\widehat{\boldsymbol\varphi}_h\in C^0(\overline{\widehat\Gamma})^d:
      \widehat{\boldsymbol\varphi}_h|_e\in\mathbb P_{k+1}(e)^d\
      \forall e\in\widehat{\mathcal T}_{\Gamma,h}\}.
\end{aligned}
\label{eq:rr-fe-spaces}
\end{equation}
We use a Taylor--Hood velocity--pressure pair on the current fluid mesh and approximate both solid displacement and velocity in $\widehat{\boldsymbol V}_{s,h}$. The Robin variable is stored on $\widehat\Gamma$.

In the fully discrete scheme, $D_\tau^A$ is given by \eqref{eq:rr-backward-euler} with the discrete velocities and ALE maps $\widehat{\boldsymbol T}_h^n$ and $\widehat{\boldsymbol T}_h^{n+1}$.

In Algorithm~1, $\mathcal E_h$ extends a prescribed trace on $\widehat\Gamma$ into the reference fluid mesh with zero exterior trace. Use compatible initial velocities and displacement and set
$\widehat{\boldsymbol{T}}_h^0=I+\mathcal E_h(\widehat{\boldsymbol\eta}_{s,h}^0|_{\widehat\Gamma})$, where $I$ denotes the identity map. Initialize
$\widehat{\boldsymbol\theta}_h^0$ by projecting $L\widehat{\boldsymbol\xi}_0-\widehat{\boldsymbol P}_s
(\widehat{\boldsymbol\eta}_0)\widehat{\boldsymbol n}_s$ onto $\widehat{\boldsymbol\Lambda}_h$ in $L^2(\widehat\Gamma)^d$.

\par\medskip
\begingroup
\small
\setlength{\parindent}{0pt}
\setlength{\parskip}{0pt}
\setlength{\abovedisplayskip}{5pt}
\setlength{\belowdisplayskip}{5pt}

\noindent\begin{minipage}{\linewidth}
\hrule\smallskip
\textbf{Algorithm 1.} Robin--Robin scheme for nonlinear FSI on moving domains.
\par\smallskip\hrule\smallskip
Given the data at $t_n$, perform the following steps for $n=0,\ldots,N-1$.
\par\smallskip
\textbf{1. ALE update.} Extend the predicted interface displacement and
compute the mesh velocity on $\Omega_{f,h}^{n+1}$:
\[
\begin{aligned}
 \widehat{\boldsymbol T}_h^{n+1}
 &= I+\mathcal E_h\!\left[
    (\widehat{\boldsymbol\eta}_{s,h}^{n}
     +\tau\widehat{\boldsymbol\xi}_{s,h}^{n})|_{\widehat\Gamma}\right],\quad
 \boldsymbol\omega_{f,h}^{n+1}
 &= \frac{\widehat{\boldsymbol T}_h^{n+1}-\widehat{\boldsymbol T}_h^n}{\tau}
    \circ(\widehat{\boldsymbol T}_h^{n+1})^{-1}.
\end{aligned}
\]
\end{minipage}\par\smallskip

\noindent\begin{minipage}{\linewidth}
\textbf{2. Fluid solve on $\Omega_{f,h}^{n+1}$.}
Find $(\boldsymbol u_{f,h}^{n+1},p_{f,h}^{n+1})
\in\boldsymbol V_{f,h}^{n+1}\times Q_{f,h}^{n+1}$ such that,
for all $(\boldsymbol v_f,q_f)$ in the same space,
\begin{equation}\label{eq:FD-F}
\begin{aligned}
 &\rho_f\bigl(D_\tau^A\boldsymbol u_{f,h}^{n+1}
   +((\boldsymbol u_{f,h}^{n+1}-\boldsymbol\omega_{f,h}^{n+1})\cdot\nabla)
       \boldsymbol u_{f,h}^{n+1},\boldsymbol v_f\bigr)_{\Omega_{f,h}^{n+1}}\\
 &\quad +(2\mu_f D(\boldsymbol u_{f,h}^{n+1}),D(\boldsymbol v_f))_{\Omega_{f,h}^{n+1}}
   -(p_{f,h}^{n+1},\nabla\cdot\boldsymbol v_f)_{\Omega_{f,h}^{n+1}}
   +(\nabla\cdot\boldsymbol u_{f,h}^{n+1},q_f)_{\Omega_{f,h}^{n+1}}\\
 &\quad + L\int_{\Gamma_h^{n+1}}\boldsymbol u_{f,h}^{n+1}\cdot\boldsymbol v_f\,\mathrm d\mu
   =(\boldsymbol f_f^{n+1},\boldsymbol v_f)_{\Omega_{f,h}^{n+1}}
   +\int_{\Gamma_h^{n+1}}
     \bigl(\widehat{\boldsymbol\theta}_h^n\circ(\widehat{\boldsymbol T}_h^{n+1})^{-1}\bigr)
     \cdot\boldsymbol v_f\,\mathrm d\mu .
\end{aligned}
\end{equation}
Here $\mathrm d\mu=
|\operatorname{cof}(\nabla[(\widehat{\boldsymbol T}_h^{n+1})^{-1}])
\,\boldsymbol n_f^{n+1}|\,\mathrm da$ is the reference surface measure
expressed on $\Gamma_h^{n+1}$, with outward unit normal $\boldsymbol n_f^{n+1}$
and current surface measure $\mathrm da$.
\end{minipage}\par\smallskip

\noindent\begin{minipage}{\linewidth}
\textbf{3. Structure solve on $\widehat\Omega_s$.}
Find $\widehat{\boldsymbol\eta}_{s,h}^{n+1}\in\widehat{\boldsymbol V}_{s,h}$,
with $\widehat{\boldsymbol\xi}_{s,h}^{n+1}=d_\tau\widehat{\boldsymbol\eta}_{s,h}^{n+1}$,
such that, for all $\widehat{\boldsymbol v}_s\in\widehat{\boldsymbol V}_{s,h}$,
\begin{equation}\label{eq:FD-S}
\begin{aligned}
 &\rho_s(d_\tau\widehat{\boldsymbol\xi}_{s,h}^{n+1},\widehat{\boldsymbol v}_s)_{\widehat\Omega_s}
  +(\widehat P_s(\widehat{\boldsymbol\eta}_{s,h}^{n+1}),
     \widehat\nabla\widehat{\boldsymbol v}_s)_{\widehat\Omega_s}
  +L\langle\widehat{\boldsymbol\xi}_{s,h}^{n+1},
           \widehat{\boldsymbol v}_s\rangle_{\widehat\Gamma}\\
 &\quad=(\widehat{\boldsymbol f}_s^{n+1},\widehat{\boldsymbol v}_s)_{\widehat\Omega_s}
  +\langle 2L(\boldsymbol u_{f,h}^{n+1}\circ\widehat{\boldsymbol T}_h^{n+1})
      -\widehat{\boldsymbol\theta}_h^n,\widehat{\boldsymbol v}_s\rangle_{\widehat\Gamma}.
\end{aligned}
\end{equation}
\end{minipage}\par\smallskip

\noindent\begin{minipage}{\linewidth}
\textbf{4. Interface update.} At the nodes of the reference interface mesh, set
\begin{equation}\label{eq:FD-I}
 \widehat{\boldsymbol\theta}_h^{n+1}
 =\widehat{\boldsymbol\theta}_h^n
  +2L\bigl(\widehat{\boldsymbol\xi}_{s,h}^{n+1}
     -\boldsymbol u_{f,h}^{n+1}\circ\widehat{\boldsymbol T}_h^{n+1}\bigr)
 \qquad\text{on }\widehat\Gamma .
\end{equation}
\hrule
\end{minipage}\par
\endgroup
\medskip

\begin{remark}
The mesh extension $\mathcal E_h$ in Step~1 can be defined by solving,
for example, a weighted Laplace problem, as in Section~5.2, or a linear
elasticity problem on the reference fluid mesh. For the linear FSI
problem on fixed domains, we set $\widehat{\boldsymbol T}_h^n=I$ at
every time level, omit the fluid convection term, and use the linear
elastic stress in the structure equation. The ALE update is then
unnecessary, and the Robin conditions and the update of
$\boldsymbol\theta_h$ are imposed directly on the fixed interface
$\Gamma$. This is the scheme analyzed in Section~4.
\end{remark}

\section{Numerical analysis}

We consider the linear FSI problem on fixed domains $\Omega_f$ and $\Omega_s$ with common interface $\Gamma$. We identify the current and reference configurations and omit the hats used in Sections~\ref{sec:moving-fsi} and~\ref{sec:scheme}. For this problem, we establish the stability of the Robin--Robin scheme and derive error estimates for the fluid velocity, solid displacement and fluid pressure.

\subsection{Stability analysis}
For $i\in\{f,s\}$, let $(\cdot,\cdot)_i$ denote the $L^2(\Omega_i)$ inner product and $\|\cdot\|_{m,i}$ the $H^m(\Omega_i)$ norm, with analogous notation on $\Gamma$. The bilinear forms in the fixed-domain problem are
\[
\begin{aligned}
 a_f(\boldsymbol u_f,\boldsymbol v_f)
   &=2\mu_f(D(\boldsymbol u_f),D(\boldsymbol v_f))_f, \qquad
 b_f(\boldsymbol v_f,q_f)=(\nabla\cdot\boldsymbol v_f,q_f)_f,\\
 a_s(\boldsymbol\eta_s,\boldsymbol v_s)
   &=2\mu_s(D(\boldsymbol\eta_s),D(\boldsymbol v_s))_s
     +\lambda_s(\nabla\cdot\boldsymbol\eta_s,\nabla\cdot\boldsymbol v_s)_s .
\end{aligned}
\]
We write $\|\boldsymbol v_i\|_i^2=a_i(\boldsymbol v_i,\boldsymbol v_i)$ and
$\delta z^{n+1}=z^{n+1}-z^n=\tau d_\tau z^{n+1}$.
Before performing the stability analysis, we introduce the algebraic identities
\begin{align}
&2a(a-b) = a^2-b^2+(a-b)^2, \label{I1}\\
&ab = \frac{1}{4}\bigl[(a+b)^2-(a-b)^2\bigr].\label{I2}
\end{align}
The discrete energy and dissipation terms are defined by
\begin{align*}
&\mathcal{E}_{h}^{n+1}=\frac{\rho_{f}}{2}\|\bu_{f,h}^{n+1}\|_{0,f}^{2}+\frac{\rho_{s}}{2}\|\boldsymbol\xi_{s,h}^{n+1}\|_{0,s}^{2}+\frac{1}{2}\|\boldsymbol\eta_{s,h}^{n+1}\|_{s}^{2},\\
&\mathcal{D}_{h}^{n+1}=\tau\|\bu_{f,h}^{n+1}\|_{f}^{2}+\frac{\rho_{f}}{2}\|\delta\bu_{f,h}^{n+1}\|_{0,f}^{2}+\frac{\rho_{s}}{2}\|\delta\boldsymbol\xi_{s,h}^{n+1}\|_{0,s}^{2}+\frac{1}{2}\|\delta\boldsymbol\eta_{s,h}^{n+1}\|_{s}^{2}.
\end{align*}
\begin{lemma}
Let
\(\bigl(\bu_{f,h}^{n+1},p_{f,h}^{n+1},
\boldsymbol\xi_{s,h}^{n+1},\boldsymbol\eta_{s,h}^{n+1},\boldsymbol\theta_h^{n+1}\bigr)\)
be defined by the linear fixed-domain form of \eqref{eq:FD-F}--\eqref{eq:FD-I}, with \(L>0\), zero body forces, and homogeneous exterior boundary data. Then, for any \(N\ge 1\),
the following energy equality holds:
\begin{align}
\mathcal{E}_{h}^{N}+\sum_{n=0}^{N-1}\mathcal{D}_{h}^{n+1}+\frac{\tau}{4 L}\|\boldsymbol\theta_{h}^{N}\|_{0,\Gamma}^{2}=\mathcal{E}_{h}^{0}+\frac{\tau}{4 L}\|\boldsymbol\theta_{h}^{0}\|_{0,\Gamma}^{2}.\label{energy_all}
\end{align}
\end{lemma}
\begin{proof}
  Choosing $\boldsymbol v_f=\tau\bu_{f,h}^{n+1}$ and $q_f=\tau p_{f,h}^{n+1}$ as the test functions in \eqref{eq:FD-F}, respectively, and using the identity \eqref{I1} for the resulting equations, we obtain
  \begin{equation}
\begin{aligned}
&\frac{\rho_{f}}{2}\Big(\|\bu_{f,h}^{n+1}\|_{0,f}^{2}-\|\bu_{f,h}^{n}\|_{0,f}^{2}+\|\delta\bu_{f,h}^{n+1}\|_{0,f}^{2}\Big)+\tau\|\bu_{f,h}^{n+1}\|_{f}^{2}
 -\tau b_f(\bu_{f,h}^{n+1},p_{f,h}^{n+1})\\
 &\quad+\tau L\dual{\bu_{f,h}^{n+1}}{\bu_{f,h}^{n+1}}{\Gamma}=\tau\dual{\boldsymbol\theta_{h}^{n}}{\bu_{f,h}^{n+1}}{\Gamma},
 \\
 &\tau b_f(\bu_{f,h}^{n+1},p_{f,h}^{n+1})=0.
\end{aligned}
\label{stab-f}
\end{equation}
Similarly, choosing $\boldsymbol v_s=\tau\boldsymbol\xi_{s,h}^{n+1}=\tau d_{\tau}\boldsymbol\eta_{s,h}^{n+1}$ as the test function in \eqref{eq:FD-S} yields
\begin{align}
&\frac{\rho_{s}}{2}\Big(\|\boldsymbol\xi_{s,h}^{n+1}\|_{0,s}^{2}-\|\boldsymbol\xi_{s,h}^{n}\|_{0,s}^{2}+\|\delta\boldsymbol\xi_{s,h}^{n+1}\|_{0,s}^{2}\Big)+\frac{1}{2}\Big(\|\boldsymbol\eta_{s,h}^{n+1}\|_{s}^{2}-\|\boldsymbol\eta_{s,h}^{n}\|_{s}^{2}+\|\delta\boldsymbol\eta_{s,h}^{n+1}\|_{s}^{2}\Big)\nonumber\\
&\quad+\tau L\dual{\boldsymbol\xi_{s,h}^{n+1}}{\boldsymbol\xi_{s,h}^{n+1}}{\Gamma}=2\tau L\dual{\bu_{f,h}^{n+1}}{\boldsymbol\xi_{s,h}^{n+1}}{\Gamma}-\tau\dual{\boldsymbol\theta_{h}^{n}}{\boldsymbol\xi_{s,h}^{n+1}}{\Gamma}.\label{stab-s}
\end{align}
Adding \eqref{stab-f} and \eqref{stab-s}, we further have
\begin{align}
\mathcal{E}_{h}^{n+1}+\mathcal{D}_{h}^{n+1}=\mathcal{E}_{h}^{n}+\tau\dual{\boldsymbol\theta_{h}^{n}- L\bu_{f,h}^{n+1}}{\bu_{f,h}^{n+1}}{\Gamma}+\tau\dual{2 L\bu_{f,h}^{n+1}-\boldsymbol\theta_{h}^{n}- L\boldsymbol\xi_{s,h}^{n+1}}{\boldsymbol\xi_{s,h}^{n+1}}{\Gamma}.\label{stab}
\end{align}
For the second and third terms on the right-hand side of \eqref{stab},
we apply the identity \eqref{I2} to obtain
\begin{align}
&\dual{\boldsymbol\theta_{h}^{n}- L\bu_{f,h}^{n+1}}{\bu_{f,h}^{n+1}}{\Gamma}=\frac{1}{4 L}\Big(\|\boldsymbol\theta_{h}^{n}\|_{0,\Gamma}^{2}-\|\boldsymbol\theta_{h}^{n}-2 L\bu_{f,h}^{n+1}\|_{0,\Gamma}^{2}\Big),\label{stab-inter1}\\
&\dual{2 L\bu_{f,h}^{n+1}-\boldsymbol\theta_{h}^{n}- L\boldsymbol\xi_{s,h}^{n+1}}{\boldsymbol\xi_{s,h}^{n+1}}{\Gamma}\nonumber\\
&\qquad=\frac{1}{4 L}\Big(\|2 L\bu_{f,h}^{n+1}-\boldsymbol\theta_{h}^{n}\|_{0,\Gamma}^{2}-\|2 L\bu_{f,h}^{n+1}-\boldsymbol\theta_{h}^{n}-2 L\boldsymbol\xi_{s,h}^{n+1}\|_{0,\Gamma}^{2}\Big).\label{stab-inter2}
\end{align}
Since the traces of $\bu_{f,h}^{n+1}$ and $\boldsymbol\xi_{s,h}^{n+1}$ belong to $\boldsymbol\Lambda_h$, taking $\boldsymbol\varphi_{h}=\boldsymbol\theta_{h}^{n+1}$ and $\boldsymbol\varphi_{h}=\boldsymbol\theta_{h}^{n}+2 L\boldsymbol\xi_{s,h}^{n+1}-2 L\bu_{f,h}^{n+1}$, one has
\begin{align}
\|\boldsymbol\theta_{h}^{n+1}\|_{0,\Gamma}^{2}=\dual{\boldsymbol\theta_{h}^{n}+2 L\boldsymbol\xi_{s,h}^{n+1}-2 L\bu_{f,h}^{n+1}}{\boldsymbol\theta_h^{n+1}}{\Gamma}=\|\boldsymbol\theta_{h}^{n}+2 L\boldsymbol\xi_{s,h}^{n+1}-2 L\bu_{f,h}^{n+1}\|_{0,\Gamma}^{2}.\label{stab-inter3}
\end{align}
Substituting \eqref{stab-inter1}-\eqref{stab-inter3} into \eqref{stab}, we further obtain
\begin{align}
\mathcal{E}_{h}^{n+1}+\mathcal{D}_{h}^{n+1}+\frac{\tau}{4 L}\|\boldsymbol\theta_{h}^{n+1}\|_{0,\Gamma}^{2}=\mathcal{E}_{h}^{n}+\frac{\tau}{4 L}\|\boldsymbol\theta_{h}^{n}\|_{0,\Gamma}^{2}.\label{energy}
\end{align}
Summing the equality \eqref{energy} over \(n=0,\dots,N-1\) yields the result \eqref{energy_all}. The proof is completed.
\end{proof}

\subsection{Preliminary results}

In the estimates below, we assume matching,
shape-regular, quasi-uniform meshes on the fixed subdomains and Korn's
inequality on both velocity spaces. Let $X$ be the common velocity trace
space on $\Gamma$, with the norm induced by $\boldsymbol V_s$, and let
$X_h$ be the common discrete velocity trace space. We assume equivalent
trace norms on the two sides, a lifting $E_h:X_h\to\boldsymbol V_{s,h}$
bounded from $X$ to $H^1(\Omega_s)^d$ independently of $h$. We identify a volume function and
its trace in interface pairings. The nodal interpolants $I_h$ on the two
subdomains, which are of degree $k+1$, agree on common traces.

For the time consistency terms, assume that $\partial_t\boldsymbol\theta$
has an extension $\boldsymbol w\in C^1([0,T];\boldsymbol V_s\cap H^{k+2}(\Omega_s)^d)$. We use projected bulk initial data and $\boldsymbol\theta_h^0=Q_h\boldsymbol\theta(0)$.
The positive constant $C$ in the estimates below may depend on the domain, the material coefficients, $T$, and the constants in the trace, Poincar\'e and interpolation inequalities, but is independent of $h$, $\tau$, and $L$. We assume enough time regularity for the indicated
differences.

We use the dynamic Ritz projection with the kinematic interface condition \cite{BurmanLiTang2025}. The projection is defined by
\begin{equation}
\begin{aligned}
 &a_f(\bu_f-\bu_{f,h}^\pi,\boldsymbol v_f)-b_f(\boldsymbol v_f,p_f-p_{f,h}^\pi)
    +a_s(\boldsymbol\eta_s-\boldsymbol\eta_{s,h}^\pi,\boldsymbol v_s)=0,\\
 &b_f(\bu_f-\bu_{f,h}^\pi,q_f)=0,\\
 &\partial_t\boldsymbol\eta_{s,h}^{\pi}=\bu_{f,h}^{\pi}
 \quad\text{on }\Gamma,\qquad
 \boldsymbol\eta_{s,h}^{\pi}(0)=I_h\boldsymbol\eta_s(0)
 \quad\text{on }\Gamma .
\end{aligned}
\label{eq:s4-coupled-projection}
\end{equation}
Here the first equation holds for all $\boldsymbol v_f\in\boldsymbol V_{f,h}$
and $\boldsymbol v_s\in\boldsymbol V_{s,h}$ with $\boldsymbol v_f=\boldsymbol v_s$
on $\Gamma$, and the second for all $q_f\in Q_{f,h}$. In the solid we set
$\boldsymbol\xi_{s,h}^{\pi}=\partial_t\boldsymbol\eta_{s,h}^{\pi}$.
For the interface variable we retain $\boldsymbol\theta_h^\pi=Q_h\boldsymbol\theta$,
where $Q_h$ is the $L^2(\Gamma)$-orthogonal projection onto
$\boldsymbol\Lambda_h$. Here $X_h\subseteq\boldsymbol\Lambda_h$.

For sufficiently smooth $(\bu_f,p_f,\boldsymbol\eta_s)$, the coupled
projection satisfies the following estimate:
\begin{align}
 &\|\bu_f-\bu_{f,h}^{\pi}\|_{1,f}
  +\|p_f-p_{f,h}^{\pi}\|_{0,f}
  +\|\boldsymbol\eta_s-\boldsymbol\eta_{s,h}^{\pi}\|_{1,s}\nonumber\\
 &\qquad\le C h^{k+1}
  \max_{0\le s\le t}\bigl(\|\bu_f(s)\|_{k+2,f}+\|p_f(s)\|_{k+1,f}
                    +\|\boldsymbol\eta_s(s)\|_{k+2,s}\bigr).
\label{eq:stokes_projection_energy_error}
\end{align}

At $t=t_{n+1}$, for any $\omega\in\{\bu_f,p_f,\boldsymbol\eta_s,\boldsymbol\xi_s,\boldsymbol\theta\}$, we decompose the error as
\begin{align*}
e_\omega^{n+1}&=\omega(t_{n+1})-\omega_h^{n+1}
=\underbrace{\omega(t_{n+1})-\omega_h^{\pi}(t_{n+1})}_{\Phi_\omega^{n+1}}
+\underbrace{\omega_h^{\pi}(t_{n+1})-\omega_h^{n+1}}_{\Psi_\omega^{n+1}}.
\end{align*}

For $\gamma=1,2$, assume that the exact solution has the regularity
required by the norms below. Differentiating the projection equations
in time and applying the preceding argument gives
\begin{equation}
\begin{aligned}
 &\|\partial_t^\gamma\Phi_{\bu_f}(t)\|_{1,f}
  +\|\partial_t^\gamma\Phi_{\boldsymbol\eta_s}(t)\|_{1,s}
  +\|\partial_t^\gamma\Phi_{\boldsymbol\xi_s}(t)\|_{0,s} \\
 &\quad\le C h^{k+1}\Bigg[
   \sum_{j=0}^{\gamma-1}
   \Bigl(
      \|\partial_t^j\bu_f(0)\|_{k+2,f}
     +\|\partial_t^j p_f(0)\|_{k+1,f}
     +\|\partial_t^j\boldsymbol\eta_s(0)\|_{k+2,s}
   \Bigr) \\
 &\qquad
   +\max_{0\le s\le t}
   \Bigl(
      \|\partial_t^\gamma\bu_f(s)\|_{k+2,f}
     +\|\partial_t^\gamma p_f(s)\|_{k+1,f}
     \\
 &\qquad\qquad+\|\partial_t^{\gamma-1}\boldsymbol\xi_s(s)\|_{k+2,s}
     +\|\partial_t^\gamma\boldsymbol\xi_s(s)\|_{k+2,s}
   \Bigr)
 \Bigg].
\end{aligned}
\label{eq:s4-projection-time-derivative}
\end{equation}
The initial terms arise because, for $j=1,\ldots,\gamma$,
\[
 \partial_t^j(\boldsymbol\eta_{s,h}^{\pi}-I_h\boldsymbol\eta_s)(0)
 =
 \partial_t^{j-1}(\bu_{f,h}^{\pi}-I_h\bu_f)(0)
 \qquad\text{on }\Gamma.
\]
Thus the initial trace at each derivative order is controlled by the
fluid projection estimate at the preceding order. Moreover,
$\partial_t^\gamma\Phi_{\boldsymbol\xi_s}
=\partial_t^{\gamma+1}\Phi_{\boldsymbol\eta_s}$ in $\Omega_s$.
Applying the solid projection estimate at order $\gamma+1$ and using
$\partial_t^\gamma\Phi_{\boldsymbol\xi_s}
=\partial_t^\gamma\Phi_{\bu_f}$ on $\Gamma$ gives the last term on
the left-hand side of \eqref{eq:s4-projection-time-derivative}.

For $\mu_h\in X_h$, a discrete solid test with trace $\mu_h$ may be
replaced by $E_h\mu_h$ in $a_s(\Phi_{\boldsymbol\eta_s},\cdot)$, by the
zero-trace tests in \eqref{eq:s4-coupled-projection}. For any
$\boldsymbol v_f\in\boldsymbol V_{f,h}$ this gives
\begin{equation}
 a_f(\Phi_{\bu_f},\boldsymbol v_f)-b_f(\boldsymbol v_f,\Phi_{p_f})
   =-a_s(\Phi_{\boldsymbol\eta_s},E_h\boldsymbol v_f).
 \label{eq:s4-interface-residual}
\end{equation}
As elsewhere in interface expressions, $E_h$ acts on the trace. When
its argument lies in $L^2(\Gamma)^d$, apply the same lifting to the
$L^2(\Gamma)$-orthogonal projection of that argument onto $X_h$. For any $\boldsymbol{\varphi}\in L^2(\Gamma)^d$, element scaling bounds its $H^1(\Omega_s)$ norm by $C h^{-1/2}\|\boldsymbol\varphi\|_{0,\Gamma}$, i.e.
\begin{align}
\|E_h\boldsymbol\varphi\|_{s}\leq Ch^{-\frac{1}{2}}\|\varphi\|_{0,\Gamma}.\label{eq:s4-lambda-bound}
\end{align}

The next lemma establishes an estimate that is useful in bounding the interface residual terms with respect to $\theta$.
\begin{lemma}
For fixed pressure degree $k\ge1$, let $\boldsymbol v_s^n=(2L)^{-1}\int_{t_n}^{t_{n+1}} I_h\boldsymbol w(t)\,dt$ for $0\le n\le\ell$, where $\boldsymbol w|_\Gamma=\partial_t\boldsymbol\theta$. Then, there exists a constant $C$ such that
\begin{align}
 \max_{0\le n\le\ell}\|\boldsymbol v_s^n\|_{1,s}
 &\le \frac{C\tau}{L}\max_{0\le t\le t_{\ell+1}}\|\boldsymbol w(t)\|_{k+2,s},\label{eq:s4-lift1}\\
\sum_{n=1}^{\ell-1}\|\boldsymbol v_s^{n+1}-\boldsymbol v_s^n\|_{1,s}
 &\le \frac{C\tau}{L}\int_0^{t_{\ell+1}}\|\partial_t\boldsymbol w(t)\|_{k+2,s}\,dt,\label{eq:s4-lift2}\\
 \|\frac{\delta\boldsymbol\theta(t_{n+1})}{2L}-\boldsymbol v_s^n\|_{0,\Gamma}
 &\le\frac{C h^{k+1}}{L}\int_{t_{n}}^{t_{n+1}}\|\boldsymbol w(t)\|_{k+2,s}\,dt.\label{eq:s4-lift}
 \end{align}
\end{lemma}
\begin{proof}
Clearly, it follows from $\|\boldsymbol w-I_h\boldsymbol w\|_{1,s}\le Ch^{k+1}\|\boldsymbol w\|_{k+2,s}$ and $h\le1$ that
 \begin{align*}
 \|I_h\boldsymbol w(t)\|_{1,s}\le C\|\boldsymbol w(t)\|_{k+2,s}. 
 \end{align*}
 Integrating over one step bounds the maximum in \eqref{eq:s4-lift1}. For the differences, translation of the time interval gives
\[
 2L(\boldsymbol v_s^{n+1}-\boldsymbol v_s^n)
 =\int_0^\tau\int_{t_n+r}^{t_{n+1}+r} I_h\partial_t\boldsymbol w(t)\,dt\,dr .
\]
For each $r\in[0,\tau]$, these intervals have disjoint interiors for $1\le n\le\ell-1$ and lie in $[0,t_{\ell+1}]$. Summing their integrals and then integrating in $r$ yields \eqref{eq:s4-lift2}. The estimate \eqref{eq:s4-lift} follows from the identity $\delta\boldsymbol\theta(t_{n+1})=\int_{t_n}^{t_{n+1}}\boldsymbol w(t)|_\Gamma\,dt$ and the trace and interpolation inequalities. The proof is completed.
\end{proof}

Finally, let $S$ be a Hilbert space and $\mathcal{A}\in H^3(0,T;S)$. On the uniform grid $t_n=n\tau$, $N\tau=T$, set $R_{\mathcal{A}}^{n+1}=d_{\tau}\mathcal{A}(t_{n+1})-\partial_{t}\mathcal{A}(t_{n+1})$.
\begin{lemma}\label{lem:s4-consistency}
    The following estimates hold:
 \begin{align}
     &\tau\sum_{n=0}^{N-1}\|\delta\mathcal{A}(t_{n+1})\|_{S}^{2}\leq\tau^{2}\int_{0}^{T}\|\partial_{t}\mathcal{A}(s)\|_{S}^{2}\,ds,\label{local_error1}\\
     &\tau\sum_{n=0}^{N-1}\|d_{\tau}\mathcal{A}(t_{n+1})\|_{S}^{2}\leq\int_{0}^{T}\|\partial_{t}\mathcal{A}(s)\|_{S}^{2}\,ds,\label{local_error11}\\
     &\tau\sum_{n=0}^{N-1}\|R_{\mathcal{A}}^{n+1}\|_{S}^{2}\leq\frac{\tau^{2}}{3}\int_{0}^{T}\|\partial_{t}^{2}\mathcal{A}(s)\|_{S}^{2}\,ds,\label{local_error4}
 \end{align}
\end{lemma}
\begin{proof}
     By the fundamental theorem of calculus, we have
     \begin{align}
       &\|\delta\mathcal{A}(t_{n+1})\|_{S}^{2}=\|\int_{t_{n}}^{t_{n+1}}\partial_{t}\mathcal{A}(s)\,ds\|_{S}^{2}.\label{local1_estimate1}
     \end{align}
     Applying the triangle inequality for integrals and the Cauchy–Schwarz inequality for \eqref{local1_estimate1} yields
     \begin{align}
        \|\delta\mathcal{A}(t_{n+1})\|_{S}^{2}&\leq\tau\int_{t_{n}}^{t_{n+1}}\|\partial_{t}\mathcal{A}(s)\|_{S}^{2}\,ds.\label{local1_estimate2}
     \end{align}
     Multiplying \eqref{local1_estimate2} by \(\tau\) and summing over \(n=0,\dots,N-1\) yields \eqref{local_error1}. Since $d_\tau\mathcal{A}(t_{n+1})=\delta\mathcal{A}(t_{n+1})/\tau$, this also gives \eqref{local_error11}. 

     Again, by the fundamental theorem of calculus, we obtain
     \begin{align}
        &\|R_{\mathcal{A}}^{n+1}\|_{S}^{2}=\|-\frac{1}{\tau}\int_{0}^{\tau} s\partial_{t}^{2}\mathcal{A}(t_{n}+s)\,ds\|_{S}^{2}.\label{local4_estimate1}
     \end{align}
     Applying the Cauchy--Schwarz inequality in $s$ and using $\int_0^\tau s^2\,ds=\tau^3/3$, we obtain from \eqref{local4_estimate1}
    \begin{align*}
       \|R_\mathcal{A}^{n+1}\|_S^2
       \le \frac{\tau}{3}\int_{t_n}^{t_{n+1}}\|\partial_{t}^{2}\mathcal{A}(r)\|_S^2\,dr .
  \end{align*}
     Multiplying by $\tau$ and summing the first bound over $n=0,\dots,N-1$ yields \eqref{local_error4}. The proof is completed.
\end{proof}

\subsection{Error estimate}
In the following analysis we use the discrete energy and dissipation terms
\begin{align*}
&\mathbb{E}_{h}^{n+1}=\frac{\rho_{f}}{2}\|\Psi_{\bu_f}^{n+1}\|_{0,f}^{2}+\frac{\rho_{s}}{2}\|\Psi_{\boldsymbol\xi_s}^{n+1}\|_{0,s}^{2}+\frac{1}{2}\|\Psi_{\boldsymbol\eta_s}^{n+1}\|_{s}^{2},\\
&\mathbb{D}_{h}^{n+1}=\tau\|\Psi_{\bu_f}^{n+1}\|_{f}^{2}+\frac{\rho_{f}}{2}\|\delta\Psi_{\bu_f}^{n+1}\|_{0,f}^{2}+\frac{\rho_{s}}{2}\|\delta\Psi_{\boldsymbol\xi_s}^{n+1}\|_{0,s}^{2}+\frac{1}{2}\|\delta\Psi_{\boldsymbol\eta_s}^{n+1}\|_{s}^{2}.
\end{align*}
For brevity, we introduce the following notation:

\begin{align*}
 \mathbb T_\tau^2
 &=\tau^2\Big[\int_0^T\Big(\|\partial_{t}^{2}\bu_f\|_{0,f}^2
   +\|\partial_{t}^{2}\boldsymbol\xi_s\|_{0,s}^2
   +\|\partial_{t}^{2}\boldsymbol\eta_{s}\|_s^2\Big)\,ds\\
   &\quad+\frac{1}{L}\max_{0\leq t\leq T}\big(\|\partial_t\bu_f\|_{k+2,f}^2+\|\partial_t p_f\|_{k+1,f}^2+\|\boldsymbol{\xi}_{s}\|_{k+2,s}^2+\|\partial_t \boldsymbol{\xi}_{s}\|_{k+2,s}^2\big)\\
 &\quad+\frac{1}{L}\max_{0\leq t\leq T}\big(\|\bu_{f}(t)\|_{k+2,f}^{2}+\|p_{f}(t)\|_{k+1,f}^{2}+\|\boldsymbol{\eta}_{s}(t)\|_{k+2,s}^{2}\big)\Big],\\
 \mathbb H_h^2
 &=h^{2k+2}\big(1+L+\frac{1}{L}\big)\Big[\max_{0\leq t\leq T}\big(\|\partial_t\bu_f\|_{k+2,f}^2+\|\partial_t p_f\|_{k+1,f}^2+\|\boldsymbol{\xi}_{s}\|_{k+2,s}^2\nonumber\\
       &\quad+\|\partial_t \boldsymbol{\xi}_{s}\|_{k+2,s}^2+\|\bu_{f}(t)\|_{k+2,f}^{2}+\|p_{f}(t)\|_{k+1,f}^{2}+\|\boldsymbol{\eta}_{s}(t)\|_{k+2,s}^{2}\big)\Big].
\end{align*}
Here $\mathbb H_h^2$ records the spatial approximation scale for the time derivatives
of the exact fields. 

Next, we establish the error equation for the fluid-structure interaction problem. Subtracting \eqref{eq:FD-F}--\eqref{eq:FD-I} from the linear fixed-domain form
of \eqref{eq:moving-weak} at $t_{n+1}$ and using the definitions of
the coupled projection and $Q_h$, we obtain the following equations:
\begin{equation}
\begin{aligned}
&\rho_{f}(d_{\tau}\Psi_{\bu_f}^{n+1},\boldsymbol v_f)_{f}+a_f(\Psi_{\bu_f}^{n+1},\boldsymbol v_f)
 -b_f(\boldsymbol v_f,\Psi_{p_f}^{n+1})
   + L\dual{\Psi_{\bu_f}^{n+1}}{\boldsymbol v_f}{\Gamma}\\
   &=\dual{\Psi_{\boldsymbol\theta}^{n}}{\boldsymbol v_f}{\Gamma}
     +\dual{\delta\boldsymbol\theta(t_{n+1})}{\boldsymbol v_f}{\Gamma}
     -L\dual{\Phi_{\bu_f}^{n+1}}{\boldsymbol v_f}{\Gamma}\\
   &\quad+a_s(\Phi_{\boldsymbol\eta_s}^{n+1},E_h\boldsymbol v_f)
     +\rho_f(R_{\bu_f}^{n+1},\boldsymbol v_f)_f
     -\rho_f(d_\tau\Phi_{\bu_f}^{n+1},\boldsymbol v_f)_f,\\
 &b_f(\Psi_{\bu_f}^{n+1},q_f)=0,\\
 &\rho_{s}(d_{\tau}\Psi_{\boldsymbol\xi_s}^{n+1},\boldsymbol v_s)_{s}+a_s(\Psi_{\boldsymbol\eta_s}^{n+1},\boldsymbol v_s)
   + L\dual{\Psi_{\boldsymbol\xi_s}^{n+1}}{\boldsymbol v_s}{\Gamma}\\
   &=2L\dual{\Psi_{\bu_f}^{n+1}}{\boldsymbol v_s}{\Gamma}
     -\dual{\Psi_{\boldsymbol\theta}^n}{\boldsymbol v_s}{\Gamma}
     -\dual{\delta\boldsymbol\theta(t_{n+1})}{\boldsymbol v_s}{\Gamma}\\
   &\quad+\rho_s(R_{\boldsymbol\xi_s}^{n+1},\boldsymbol v_s)_s
     -\rho_s(d_\tau\Phi_{\boldsymbol\xi_s}^{n+1},\boldsymbol v_s)_s+L\dual{\Phi_{\bu_f}^{n+1}}{\boldsymbol v_s}{\Gamma}
         -a_s(\Phi_{\boldsymbol\eta_s}^{n+1},\boldsymbol v_s),\\
   &\dual{\Psi_{\boldsymbol\theta}^{n+1}}{\boldsymbol\varphi_h}{\Gamma}
    =\dual{\Psi_{\boldsymbol\theta}^{n}}{\boldsymbol\varphi_h}{\Gamma}
     +2L\dual{\Psi_{\boldsymbol\xi_s}^{n+1}-\Psi_{\bu_f}^{n+1}}{\boldsymbol\varphi_h}{\Gamma}+\dual{\delta\boldsymbol\theta(t_{n+1})}{\boldsymbol\varphi_h}{\Gamma},
\end{aligned}
\label{error_equation1}
\end{equation}

Choosing $\boldsymbol v_f=\tau\Psi_{\bu_f}^{n+1}$, $q_f=\tau\Psi_{p_f}^{n+1}$,
$\boldsymbol v_s=\tau\Psi_{\boldsymbol\xi_s}^{n+1}$ and
$\boldsymbol\varphi_h=\tau\Psi_{\boldsymbol\theta}^{n+1}/(2L)$ in
\eqref{error_equation1}, using \eqref{I1} and the relation
$\Psi_{\boldsymbol\xi_s}^{n+1}=d_\tau\Psi_{\boldsymbol\eta_s}^{n+1}
-R_{\boldsymbol\eta_{s,h}^{\pi}}^{n+1}$, and adding the resulting equations, we obtain
\begin{equation}
\begin{aligned}
 &\mathbb E_h^{n+1}+\mathbb D_h^{n+1}
  +L\tau\|\Psi_{\bu_f}^{n+1}\|_{0,\Gamma}^2
  +L\tau\|\Psi_{\boldsymbol\xi_s}^{n+1}\|_{0,\Gamma}^2\\
 &\quad+\frac{\tau}{4L}
  \big(\|\Psi_{\boldsymbol\theta}^{n+1}\|_{0,\Gamma}^2+
        \|\delta\Psi_{\boldsymbol\theta}^{n+1}\|_{0,\Gamma}^2\big)\\
 &=\mathbb E_h^n+\frac{\tau}{4L}\|\Psi_{\boldsymbol\theta}^n\|_{0,\Gamma}^2
   +\tau\dual{\Psi_{\boldsymbol\theta}^{n}}{\Psi_{\bu_f}^{n+1}}{\Gamma}
   +\tau\dual{\delta\boldsymbol\theta(t_{n+1})}{\Psi_{\bu_f}^{n+1}}{\Gamma}\\
 &\quad+\rho_f\tau(R_{\bu_f}^{n+1},\Psi_{\bu_f}^{n+1})_f
   -\rho_f\tau(d_\tau\Phi_{\bu_f}^{n+1},\Psi_{\bu_f}^{n+1})_f
   +2L\tau\dual{\Psi_{\bu_f}^{n+1}}{\Psi_{\boldsymbol\xi_s}^{n+1}}{\Gamma}\\
 &\quad-\tau\dual{\Psi_{\boldsymbol\theta}^{n}}{\Psi_{\boldsymbol\xi_s}^{n+1}}{\Gamma}
   -\tau\dual{\delta\boldsymbol\theta(t_{n+1})}{\Psi_{\boldsymbol\xi_s}^{n+1}}{\Gamma}
   +\rho_s\tau(R_{\boldsymbol\xi_s}^{n+1},\Psi_{\boldsymbol\xi_s}^{n+1})_s\\
 &\quad-\rho_s\tau(d_\tau\Phi_{\boldsymbol\xi_s}^{n+1},\Psi_{\boldsymbol\xi_s}^{n+1})_s
   +\tau a_s(\Psi_{\boldsymbol\eta_s}^{n+1},R_{\boldsymbol\eta_{s,h}^{\pi}}^{n+1})
   +\tau\dual{\Psi_{\boldsymbol\xi_s}^{n+1}}{\Psi_{\boldsymbol\theta}^{n+1}}{\Gamma}\\
 &\quad-\tau\dual{\Psi_{\bu_f}^{n+1}}{\Psi_{\boldsymbol\theta}^{n+1}}{\Gamma}
   +\frac{\tau}{2L}\dual{\delta\boldsymbol\theta(t_{n+1})}{\Psi_{\boldsymbol\theta}^{n+1}}{\Gamma}
   +L\tau\dual{\Phi_{\bu_f}^{n+1}}
                  {\Psi_{\boldsymbol\xi_s}^{n+1}-\Psi_{\bu_f}^{n+1}}{\Gamma}\\
                  &\quad
 -\tau a_s\big(\Phi_{\boldsymbol\eta_s}^{n+1},
              E_h(\Psi_{\boldsymbol\xi_s}^{n+1}-\Psi_{\bu_f}^{n+1})\big).
\end{aligned}
\label{error_equation3}
\end{equation}
Completing the square gives
\begin{equation}
\begin{aligned}
 &L\|\Psi_{\bu_f}^{n+1}\|_{0,\Gamma}^2+L\|\Psi_{\boldsymbol\xi_s}^{n+1}\|_{0,\Gamma}^2
   -2L\dual{\Psi_{\bu_f}^{n+1}}{\Psi_{\boldsymbol\xi_s}^{n+1}}{\Gamma}+\dual{\delta\boldsymbol\theta(t_{n+1})}{\Psi_{\boldsymbol\xi_s}^{n+1}-\Psi_{\bu_f}^{n+1}}{\Gamma}\\
 &=L\Big\|\Psi_{\boldsymbol\xi_s}^{n+1}-\Psi_{\bu_f}^{n+1}
    +\frac1{2L}\delta\boldsymbol\theta(t_{n+1})\Big\|_{0,\Gamma}^2
    -\frac1{4L}\|\delta\boldsymbol\theta(t_{n+1})\|_{0,\Gamma}^2 .
\end{aligned}
\label{Gamma_id}
\end{equation}
We take projected initial data, so that $\mathbb E_h^0=0$ and
$\Psi_{\boldsymbol\theta}^0=0$. Substituting \eqref{Gamma_id} into
\eqref{error_equation3} and summing over $n=0,\ldots,\ell$, $0\le\ell\le N-1$,
we obtain
\begin{equation}
\begin{aligned}
 &\mathbb E_h^{\ell+1}+\frac{\tau}{4L}\|\Psi_{\boldsymbol\theta}^{\ell+1}\|_{0,\Gamma}^2
   +\sum_{n=0}^{\ell}\mathbb D_h^{n+1}\\
 &\quad+\sum_{n=0}^{\ell}\left(
 L\tau\Big\|\Psi_{\boldsymbol\xi_s}^{n+1}-\Psi_{\bu_f}^{n+1}
    +\frac1{2L}\delta\boldsymbol\theta(t_{n+1})\Big\|_{0,\Gamma}^2
    +\frac{\tau}{4L}\|\delta\Psi_{\boldsymbol\theta}^{n+1}\|_{0,\Gamma}^2\right)\\
 &=\sum_{n=0}^{\ell}\left(\mathbb R_1+\mathbb R_2+\mathbb R_3+\mathbb R_4
      +\frac{\tau}{4L}\|\delta\boldsymbol\theta(t_{n+1})\|_{0,\Gamma}^2\right),
\end{aligned}
\label{error_equation4}
\end{equation}
where
\begin{align*}
&\mathbb{R}_{1}=\rho_{f}\tau(R_{\bu_f}^{n+1},\Psi_{\bu_f}^{n+1})_{f}+\rho_{s}\tau(R_{\boldsymbol\xi_s}^{n+1},\Psi_{\boldsymbol\xi_s}^{n+1})_{s}+\tau a_s(\Psi_{\boldsymbol\eta_s}^{n+1},R_{\boldsymbol\eta_{s,h}^{\pi}}^{n+1}),\\
&\mathbb{R}_{2}=-\rho_{f}\tau(d_{\tau}\Phi_{\bu_f}^{n+1},\Psi_{\bu_f}^{n+1})_{f}-\rho_{s}\tau(d_{\tau}\Phi_{\boldsymbol\xi_s}^{n+1},\Psi_{\boldsymbol\xi_s}^{n+1})_{s},\\
&\mathbb{R}_{3}=\tau\dual{\Psi_{\boldsymbol\xi_s}^{n+1}-\Psi_{\bu_f}^{n+1}}{\delta\Psi_{\boldsymbol\theta}^{n+1}}{\Gamma}+\frac{\tau}{2 L}\dual{\delta\boldsymbol\theta(t_{n+1})}{\Psi_{\boldsymbol\theta}^{n+1}}{\Gamma},\\
&\mathbb R_4=L\tau\dual{\Phi_{\bu_f}^{n+1}}
                  {\Psi_{\boldsymbol\xi_s}^{n+1}-\Psi_{\bu_f}^{n+1}}{\Gamma}
 -\tau a_s\big(\Phi_{\boldsymbol\eta_s}^{n+1},
              E_h(\Psi_{\boldsymbol\xi_s}^{n+1}-\Psi_{\bu_f}^{n+1})\big).
\end{align*}

Based on \eqref{error_equation4}, we establish the following estimate.
\begin{theorem}\label{thrm4.5}
 Under sufficient regularity of the solution, 
for each fixed $L>0$ and $0\le\ell\le N-1$, there exists a constant $C$ such that
 \begin{align}
 &\max_{0\le j\le\ell+1}\big(\mathbb E_h^{j}+\frac{\tau}{4L}\|\Psi_{\boldsymbol\theta}^{j}\|_{0,\Gamma}^2\big)
         +\sum_{n=0}^{\ell}\mathbb D_h^{n+1}\nonumber\\
 &\le \exp(T)\Big[C\mathbb{T}_{\tau}^{2}+C\mathbb{H}_{h}^{2}+C\big(1+\frac{1}{L}\big) h^{2k+2}\int_{0}^{t_{\ell+1}}\|\boldsymbol w(t)\|_{k+2,s}^{2}\,dt\nonumber\\
 &\quad+C\tau^{2}\left(1+\frac{1}{L}\right)^{2}\Big(\max_{0\le t\le t_{\ell+1}}\|\boldsymbol w(t)\|_{k+2,s}^{2}+\int_0^{t_{\ell+1}}\|\partial_t\boldsymbol w(t)\|^{2}_{k+2,s}\,dt\Big)\Big].
 \label{error_estimate0}
\end{align}
\end{theorem}

\begin{proof}
To estimate the right-hand side of \eqref{error_equation4}, we first consider
$\mathbb R_1$ and $\mathbb R_2$. In each pairing, we write $\Psi_\omega^{n+1}=\Psi_\omega^n+\delta\Psi_\omega^{n+1}$. The Cauchy--Schwarz and Young inequalities, together with \eqref{local_error4}, then give
\begin{align}
 \sum_{n=0}^{l}\mathbb R_1
       &\le C\big(\mathbb{T}_{\tau}^{2}+\mathbb{H}_{h}^{2}\big)+\sum_{n=0}^{l}\big(\frac{\tau}{8}\mathbb E_h^n
       +\frac14\mathbb D_h^{n+1}\big),
 \label{estimate_r1}
\end{align}
where we use the equality $
R_{\boldsymbol\eta^\pi_{s,h}}^{n+1}
=
R_{\boldsymbol\eta_s}^{n+1}
-d_\tau\Phi_{\boldsymbol\eta_s}^{n+1}
+\partial_t\Phi_{\boldsymbol\eta_s}(t_{n+1})$.

Applying the same two inequalities to $\mathbb{R}_2$ and using the estimates \eqref{local_error11} and \eqref{eq:s4-projection-time-derivative} for the resulting inequality, we obtain
\begin{align}
 \sum_{n=0}^{l}\mathbb R_2
 &\le C\mathbb{H}_{h}^{2}+\sum_{n=0}^{l}\big(\frac{\tau}{8}\mathbb{E}_{h}^{n}+\frac14\mathbb{D}_{h}^{n+1}\big).
 \label{estimate_r2}
\end{align} 
For the term $\mathbb R_3$, we can rewrite it as
\begin{align}
 \mathbb R_3
 &=\tau\dual{\Psi_{\boldsymbol\xi_s}^{n+1}-\Psi_{\bu_f}^{n+1}
       +\frac1{2L}\delta\boldsymbol\theta(t_{n+1})}{\delta\Psi_{\boldsymbol\theta}^{n+1}}{\Gamma}
    -\frac{\tau}{2L}\dual{\delta\boldsymbol\theta(t_{n+1})}{\delta\Psi_{\boldsymbol\theta}^{n+1}}{\Gamma}
       \nonumber\\
 &\quad+\frac{\tau}{2L}\dual{\delta\boldsymbol\theta(t_{n+1})}{\Psi_{\boldsymbol\theta}^{n+1}}{\Gamma}
       \nonumber\\
 &=\tau\dual{\Psi_{\boldsymbol\xi_s}^{n+1}-\Psi_{\bu_f}^{n+1}
       +\frac1{2L}\delta\boldsymbol\theta(t_{n+1})}{\delta\Psi_{\boldsymbol\theta}^{n+1}}{\Gamma}
    +\frac{\tau}{2L}\dual{\delta\boldsymbol\theta(t_{n+1})}{\Psi_{\boldsymbol\theta}^{n}}{\Gamma}.
 \label{theta_re}
\end{align}
Applying Young's inequality to the first term in \eqref{theta_re}, we obtain
\begin{align}
 \mathbb R_3
 &\le L\tau\Big\|\Psi_{\boldsymbol\xi_s}^{n+1}-\Psi_{\bu_f}^{n+1}
        +\frac1{2L}\delta\boldsymbol\theta(t_{n+1})\Big\|_{0,\Gamma}^2
      +\frac{\tau}{4L}\|\delta\Psi_{\boldsymbol\theta}^{n+1}\|_{0,\Gamma}^2+\frac{\tau}{2L}\dual{\delta\boldsymbol\theta(t_{n+1})}{\Psi_{\boldsymbol\theta}^{n}}{\Gamma}.
 \label{estimate_r3}
\end{align}
The first two terms in \eqref{estimate_r3} cancel the two squared interface terms in \eqref{error_equation4}. We next estimate the third term in \eqref{estimate_r3}. Since $\Psi_{\boldsymbol\theta}^0=0$, the third term of $\mathbb R_3$ contributes only for $1\le n\le\ell$. Adding and subtracting $\boldsymbol v_s^n$ in the last pairing of \eqref{estimate_r3} gives
\begin{align}
 \frac{\tau}{2L}\sum_{n=0}^{\ell}\dual{\Psi_{\boldsymbol\theta}^n}{\delta\boldsymbol\theta(t_{n+1})}{\Gamma}
 =\tau\sum_{n=1}^{\ell}\dual{\Psi_{\boldsymbol\theta}^n}{\boldsymbol v_s^n}{\Gamma}
 +\tau\sum_{n=1}^{\ell}\dual{\Psi_{\boldsymbol\theta}^n}{\frac{\delta\boldsymbol\theta(t_{n+1})}{2L}-\boldsymbol v_s^n}{\Gamma}.\label{the_second_term}
\end{align}
Testing the solid equation in \eqref{error_equation1} at $t_n$ with $\boldsymbol v_s^n$, multiplying the resulting identity by $\tau$, and summing over $n=1,\ldots,\ell$, we arrive at
\begin{align}
 &\tau\sum_{n=1}^{\ell}\Big[\rho_s(d_\tau\Psi_{\boldsymbol\xi_s}^n,\boldsymbol v_s^n)_s
   +a_s(\Psi_{\boldsymbol\eta_s}^n,\boldsymbol v_s^n)+L\dual{\Psi_{\boldsymbol\xi_s}^n}{\boldsymbol v_s^n}{\Gamma}\nonumber\Big]\\
 &=\tau\sum_{n=1}^{\ell}\Big[\dual{2L\Psi_{\bu_f}^n-\Psi_{\boldsymbol\theta}^{n-1}-\delta\boldsymbol\theta(t_n)}{\boldsymbol v_s^n}{\Gamma}
        +\rho_s(R_{\boldsymbol\xi_s}^n-d_\tau\Phi_{\boldsymbol\xi_s}^n,\boldsymbol v_s^n)_s\nonumber\\[-2pt]
 &\quad+L\dual{\Phi_{\bu_f}^n}{\boldsymbol v_s^n}{\Gamma}
        -a_s(\Phi_{\boldsymbol\eta_s}^n,\boldsymbol v_s^n)\Big].\label{the_first_term_indentity}
\end{align}
At each time level, testing the interface update equation in \eqref{error_equation1} with the trace of $\boldsymbol v_s^n$ on $\Gamma$ yields
\begin{align}
 \dual{2L\Psi_{\bu_f}^n-\Psi_{\boldsymbol\theta}^{n-1}-\delta\boldsymbol\theta(t_n)}{\boldsymbol v_s^n}{\Gamma}
 =\dual{2L\Psi_{\boldsymbol\xi_s}^n-\Psi_{\boldsymbol\theta}^{n}}{\boldsymbol v_s^n}{\Gamma}.\label{combine_term}
\end{align}
Substituting the identity \eqref{combine_term} and $\Psi_{\boldsymbol\xi_s}^n=d_\tau\Psi_{\boldsymbol\eta_s}^n-R_{\boldsymbol\eta_{s,h}^{\pi}}^n$ into \eqref{the_first_term_indentity}, and using the resulting equation, we can rewrite \eqref{the_second_term} as
\begin{align}
 &\frac{\tau}{2L}\sum_{n=0}^{\ell}\dual{\Psi_{\boldsymbol\theta}^n}{\delta\boldsymbol\theta(t_{n+1})}{\Gamma}\nonumber\\
 &=\underbrace{L\tau\sum_{n=1}^{\ell}\dual{d_\tau\Psi_{\boldsymbol\eta_s}^n}{\boldsymbol v_s^n}{\Gamma}
   -\rho_s\tau\sum_{n=1}^{\ell}(d_\tau\Psi_{\boldsymbol\xi_s}^n,\boldsymbol v_s^n)_s}_{\mathbb{R}_{31}}\nonumber\\
 &\quad\underbrace{-\tau\sum_{n=1}^{\ell}a_s(\Psi_{\boldsymbol\eta_s}^n,\boldsymbol v_s^n)}_{\mathbb{R}_{32}}
   \underbrace{-L\tau\sum_{n=1}^{\ell}\dual{R_{\boldsymbol\eta_{s,h}^{\pi}}^n}{\boldsymbol v_s^n}{\Gamma}+\rho_s\tau\sum_{n=1}^{\ell}(R_{\boldsymbol\xi_s}^n-d_\tau\Phi_{\boldsymbol\xi_s}^n,\boldsymbol v_s^n)_s}_{\mathbb{R}_{33}}\nonumber\\
 &\quad
   +\underbrace{\tau\sum_{n=1}^{\ell}\Big[L\dual{\Phi_{\bu_f}^n}{\boldsymbol v_s^n}{\Gamma}
                    -a_s(\Phi_{\boldsymbol\eta_s}^n,\boldsymbol v_s^n)\Big]}_{\mathbb{R}_{34}}+\underbrace{\tau\sum_{n=1}^{\ell}\dual{\Psi_{\boldsymbol\theta}^n}{\frac{\delta\boldsymbol\theta(t_{n+1})}{2L}-\boldsymbol v_s^n}{\Gamma}}_{\mathbb{R}_{35}}\nonumber\\
                    &:=\mathbb{R}_{31}+\mathbb{R}_{32}+\mathbb{R}_{33}+\mathbb{R}_{34}+\mathbb{R}_{35}.\label{R_3_identity}
\end{align}
Before estimating the term $\mathbb{R}_{3i}(i=1,\cdots,5)$, it follows from inequality \eqref{eq:s4-lift1} that the common test factor satisfies
\begin{align}
 \left(\tau\sum_{n=1}^{\ell}\|\boldsymbol v_s^n\|_{1,s}^2\right)^{1/2}
 \le\sqrt{t_\ell}\max_{1\le n\le\ell}\|\boldsymbol v_s^n\|_{1,s}
 \le\frac{C\tau}{L}\max_{t_1\le t\le t_{\ell+1}}\|\boldsymbol w(t)\|_{k+2,s}.\label{vs_estimate}
\end{align}
Since $\Psi_{\boldsymbol\eta_s}^0=\Psi_{\boldsymbol\xi_s}^0=0$, summation by parts applied to the term $\mathbb{R}_{31}$ in the first line gives
\begin{align}
 &L\tau\sum_{n=1}^{\ell}\dual{d_\tau\Psi_{\boldsymbol\eta_s}^n}{\boldsymbol v_s^n}{\Gamma}
   -\rho_s\tau\sum_{n=1}^{\ell}(d_\tau\Psi_{\boldsymbol\xi_s}^n,\boldsymbol v_s^n)_s\nonumber\\
 &=L\dual{\Psi_{\boldsymbol\eta_s}^{\ell}}{\boldsymbol v_s^\ell}{\Gamma}
   -\rho_s(\Psi_{\boldsymbol\xi_s}^{\ell},\boldsymbol v_s^\ell)_s
   -\sum_{n=1}^{\ell-1}\Big[L\dual{\Psi_{\boldsymbol\eta_s}^n}{\boldsymbol v_s^{n+1}-\boldsymbol v_s^n}{\Gamma}
                -\rho_s(\Psi_{\boldsymbol\xi_s}^n,\boldsymbol v_s^{n+1}-\boldsymbol v_s^n)_s\Big].\label{R_31_rewrite}
\end{align}
Applying the trace and Korn inequalities to \eqref{R_31_rewrite}, and using the estimates \eqref{eq:s4-lift2} and \eqref{vs_estimate} yields
\begin{align}
\mathbb{R}_{31}\le C\tau\left(1+\frac{1}{L}\right)\Big(\max_{0\le t\le t_{\ell+1}}\|\boldsymbol w(t)\|_{k+2,s}
+\int_0^{t_{\ell+1}}\|\partial_t\boldsymbol w(t)\|_{k+2,s}\,dt \Big)\cdot\max_{0\le j\le\ell}\sqrt{\mathbb E_h^j}.\label{R_31_estimate}
\end{align}
For the elastic term $\mathbb{R}_{32}$, we use the Korn and Cauchy--Schwarz inequalities, together with \eqref{vs_estimate} to obtain
\begin{align}
 \mathbb{R}_{32}&\le\frac{C\tau}{L}
 \max_{t_1\le t\le t_{\ell+1}}\|\boldsymbol w(t)\|_{k+2,s}\,
 \cdot\max_{0\le j\le\ell}\sqrt{\mathbb E_h^j}.\label{R_32_estimate}
\end{align}
Moreover, using the Cauchy--Schwarz inequality, \eqref{local_error11}--\eqref{local_error4}, \eqref{eq:s4-projection-time-derivative} and \eqref{vs_estimate} for $\mathbb{R}_{33}$, we arrive at
\begin{align}
 &\mathbb{R}_{33}\le C\max_{t_1\le t\le t_{\ell+1}}\|\boldsymbol w(t)\|_{k+2,s}
 \Big[\tau\Big(1+\frac{1}{L}\Big)\mathbb{T}_{\tau}
             +\frac{\tau}{L}\mathbb{H}_{h}\Big].\label{R_33_estimate}
\end{align}
For the term $\mathbb{R}_{34}$, we employ the Cauchy-Schwarz inequality, \eqref{eq:stokes_projection_energy_error} and \eqref{vs_estimate} to obtain
\begin{align}
 &\mathbb{R}_{34}\leq C\tau\big(1+\frac{1}{L}\big)\max_{t_1\le t\le t_{\ell+1}}\|\boldsymbol w(t)\|_{k+2,s}\cdot\mathbb{H}_{h}.\label{R_34_estimate}
\end{align}
For the last term $\mathbb{R}_{35}$, the Cauchy--Schwarz and Young inequalities, together with the estimate \eqref{eq:s4-lift} yield
\begin{align}
 &\mathbb{R}_{35}
\le\frac{\tau^{2}}{16L}\sum_{n=1}^{\ell}\|\Psi_{\boldsymbol\theta}^n\|_{0,\Gamma}^{2}+\frac{ Ch^{2k+2}}{L}
              \int_{t_{1}}^{t_{\ell + 1}}\|\boldsymbol w(t)\|_{k+2,s}^{2}\,dt.\label{estimate_for_second_term_4-39}
\end{align}
Substituting \eqref{R_31_estimate}--\eqref{estimate_for_second_term_4-39} into \eqref{R_3_identity} yields
\begin{align}
 &\left|\frac{\tau}{2L}\sum_{n=0}^{\ell}\dual{\Psi_{\boldsymbol\theta}^n}{\delta\boldsymbol\theta(t_{n+1})}{\Gamma}\right|\nonumber\\
 &\leq C\tau^{2}\left(1+\frac{1}{L}\right)^{2}\Big(\max_{0\le t\le t_{\ell+1}}\|\boldsymbol w(t)\|_{k+2,s}^{2}+\int_0^{t_{\ell+1}}\|\partial_t\boldsymbol w(t)\|^{2}_{k+2,s}\,dt\Big)\nonumber\\
&\quad+\frac{ Ch^{2k+2}}{L}
              \int_{t_{1}}^{t_{\ell + 1}}\|\boldsymbol w(t)\|_{k+2,s}^{2}\,dt+C\mathbb{T}_{\tau}^{2}+C\mathbb{H}_{h}^{2}+\frac{1}{2}\max_{0\le j\le\ell}\mathbb E_h^j+\frac{\tau^{2}}{16L}\sum_{n=1}^{\ell}\|\Psi_{\boldsymbol\theta}^n\|_{0,\Gamma}^{2}.\label{R_3_estimate}
\end{align}

Finally, we estimate the term $\mathbb R_4$. Using the interface update equation in \eqref{error_equation1}, we rewrite the term $\mathbb{R}_{4}$ as follows:
\begin{align*}
 \sum_{n=0}^{\ell}\mathbb R_4
 &=\underbrace{\frac{\tau}{2L}\sum_{n=0}^{\ell}\Big[L\dual{\Phi_{\bu_f}^{n+1}}{E_h\delta\Psi_{\boldsymbol\theta}^{n+1}}{\Gamma}
                   -a_s(\Phi_{\boldsymbol\eta_s}^{n+1},E_h\delta\Psi_{\boldsymbol\theta}^{n+1})\Big]}_{\mathbb{R}_{41}}\\
 &\quad+\underbrace{\frac{\tau}{2L}\sum_{n=0}^{\ell}\Big[-L\dual{\Phi_{\bu_f}^{n+1}}{E_h\delta\boldsymbol\theta(t_{n+1})}{\Gamma}
                   +a_s(\Phi_{\boldsymbol\eta_s}^{n+1},E_h\delta\boldsymbol\theta(t_{n+1}))\Big]}_{\mathbb{R}_{42}}\\
 &:=\mathbb{R}_{41}+\mathbb{R}_{42}.
\end{align*}

Since $\Psi_{\boldsymbol\theta}^0=0$, we use the summation by parts formula for $\mathbb{R}_{41}$ to obtain
\begin{align*}
 \mathbb{R}_{41}&=\frac{\tau}{2L}\Big[L\dual{\Phi_{\bu_f}^{\ell+1}}{E_h\Psi_{\boldsymbol\theta}^{\ell+1}}{\Gamma}
                      -a_s(\Phi_{\boldsymbol\eta_s}^{\ell+1},E_h\Psi_{\boldsymbol\theta}^{\ell+1})\Big]\\
 &\quad-\frac{\tau}{2L}\sum_{n=1}^{\ell}\Big[L\dual{\Phi_{\bu_f}^{n+1}-\Phi_{\bu_f}^n}{E_h\Psi_{\boldsymbol\theta}^n}{\Gamma}
                 -a_s(\Phi_{\boldsymbol\eta_s}^{n+1}-\Phi_{\boldsymbol\eta_s}^n,E_h\Psi_{\boldsymbol\theta}^n)\Big].
\end{align*}
For the term $\mathbb{R}_{41}$, we apply the Cauchy-Schwarz inequality, \eqref{eq:stokes_projection_energy_error}, \eqref{eq:s4-projection-time-derivative}, \eqref{eq:s4-lambda-bound}, \eqref{local_error1} and Young inequalities to obtain
\begin{align}
 \mathbb{R}_{41}\le&\frac{\tau}{16L}\max_{0\le j\le\ell+1}\|\Psi_{\boldsymbol\theta}^j\|_{0,\Gamma}^2+C\mathbb{T}_{\tau}^{2}+C\mathbb{H}_{h}^{2}.\label{R_41_estimate}
\end{align}
where we use the inequality $2\tau h^{2k+1}\le h^{2k+2}+\tau^2h^{2k}$, $h\le1$.

To bound the term $\mathbb{R}_{42}$, we first rewrite it as follows:
\begin{align*}
\mathbb{R}_{42}&=\tau\sum_{n=0}^{\ell}\Big[-L\dual{\Phi_{\bu_f}^{n+1}}{\boldsymbol v_s^n}{\Gamma}
                     +a_s(\Phi_{\boldsymbol\eta_s}^{n+1},\boldsymbol v_s^n)\Big]\\
 &\quad+\frac{\tau}{2L}\sum_{n=0}^{\ell}\Big[-L\dual{\Phi_{\bu_f}^{n+1}}{E_h(\delta\boldsymbol\theta(t_{n+1})-2L\boldsymbol v_s^n)}{\Gamma}
      \\
 &\quad+a_s\big(\Phi_{\boldsymbol\eta_s}^{n+1},E_h(\delta\boldsymbol\theta(t_{n+1})-2L\boldsymbol v_s^n)\big)\Big].
\end{align*}
For $h\leq 1$, the spatial factor satisfies
$h^{2k+2}(1+h^{-1/2}/L)\le (1+L^{-1})h^{k+1}$. Applying the Cauchy--Schwarz inequality, the trace inequality, \eqref{eq:s4-lambda-bound}, and Young inequality to $\mathbb{R}_{42}$, and then combining the resulting inequality with the estimates \eqref{eq:stokes_projection_energy_error} and \eqref{eq:s4-lift}, yields
\begin{align}
\mathbb{R}_{42}&\leq C\big(1+\frac{1}{L}\big)\tau^{2}\Big(\max_{0\le t\le t_{\ell+1}}\|\boldsymbol w(t)\|^{2}_{k+2,s}+\int_{0}^{t_{\ell+1}}\|\boldsymbol w(t)\|_{k+2,s}^{2}\,dt\Big)+C\mathbb{H}_{h}^{2}.\label{R_42_estimate}
\end{align}
Thus, we obtain the estimate of $\mathbb{R}_{4}$ from \eqref{R_41_estimate} and \eqref{R_42_estimate}.

For each terminal index $1\le m\le\ell+1$, the two maximum terms
on the right satisfy
\[
 \frac12\max_{0\le j<m}\mathbb E_h^j
 +\frac{\tau}{16L}\max_{0\le j\le m}
      \|\Psi_{\boldsymbol\theta}^j\|_{0,\Gamma}^2
 \le \frac34\max_{0\le j\le m}
      \left(\mathbb E_h^j+
      \frac{\tau}{4L}\|\Psi_{\boldsymbol\theta}^j\|_{0,\Gamma}^2\right).
\]
Then substituting the estimates \eqref{estimate_r1}, \eqref{estimate_r2}, \eqref{estimate_r3}, \eqref{R_3_estimate}, \eqref{R_41_estimate} and \eqref{R_42_estimate} into \eqref{error_equation4}, and rearranging the terms yields
\begin{align}
 &\frac{1}{4}\max_{0\le j\le\ell+1}\big(\mathbb E_h^{j}+\frac{\tau}{4L}\|\Psi_{\boldsymbol\theta}^{j}\|_{0,\Gamma}^2 +\frac{1}{2}\sum_{n=0}^{j-1}\mathbb D_h^{n+1}\big)\nonumber\\
 &\le C\mathbb{T}_{\tau}^{2}+C\mathbb{H}_{h}^{2}+\frac{\tau}{4}\sum_{n=0}^{l}\mathbb E_h^n+\frac{\tau^{2}}{16L}\sum_{n=1}^{\ell}\|\Psi_{\boldsymbol\theta}^n\|_{0,\Gamma}^{2}\nonumber\\
 &\quad+C\big(1+\frac{1}{L}\big) h^{2k+2}\int_{0}^{t_{\ell+1}}\|\boldsymbol w(t)\|_{k+2,s}^{2}\,dt\nonumber\\
 &\quad+C\tau^{2}\left(1+\frac{1}{L}\right)^{2}\Big(\max_{0\le t\le t_{\ell+1}}\|\boldsymbol w(t)\|_{k+2,s}^{2}+\int_0^{t_{\ell+1}}\|\partial_t\boldsymbol w(t)\|^{2}_{k+2,s}\,dt\Big).\label{error_estimate1}
\end{align}
Finally, applying the Gr\"onwall inequality for \eqref{error_estimate1}, we deduce that \eqref{error_estimate0} holds. The proof is completed.
\end{proof}
\begin{remark}
Estimate~\eqref{error_estimate0} holds for any fixed Robin parameter
$L>0$, which may be chosen independently of $\tau$ and $h$.
The factors $1+L+L^{-1}$ and $(1+L^{-1})^2$ in the bound show that
the estimate is not uniform as $L\to 0$ or $L\to\infty$.
This dependence is consistent with the manufactured-solution results
in Section~\ref{subsec:num-manufactured}, where intermediate values
of $L$ give smaller fluid velocity errors on the meshes tested.
\end{remark}

It is well known that the Taylor--Hood pair $\mathbf{V}_{f,h}\times Q_{f,h}$ satisfies the discrete inf--sup condition:
\begin{align}
 \beta_0\|q_f\|_{0,f}\le
 \sup_{0\ne\boldsymbol v_f\in\boldsymbol V_{f,h}}
 \frac{b_f(\boldsymbol v_f,q_f)}{\|\boldsymbol v_f\|_{1,f}},
 \qquad \forall~q_f\in Q_{f,h},\label{eq:discrete_fluid_inf_sup}
\end{align}
where $\beta_0>0$ is independent of $h$.

 Let the positive constant $C_L$ be independent of $h$, $\tau$, and $\ell$, but depend on the material coefficients, the domain, suitable norms of the exact solution, the inf-sup condition constant, and $L$ and $L^{-1}$. We then establish the estimate for the fluid pressure by a lemma.
\begin{lemma}\label{lem4.6}
Assume sufficient regularity of the solution and $\boldsymbol w\in C^2([0,T];\allowbreak H^{k+2}(\Omega_s)^d)$. If $\partial_t\boldsymbol\theta(0)=0$ on $\Gamma$ and
\begin{align}
 \big|L\langle\Phi_{\bu_f}^0,\boldsymbol\mu_h\rangle_\Gamma
       -a_s(\Phi_{\boldsymbol\eta_s}^0,E_h\boldsymbol\mu_h)\big|
 \le C_L h^{k+3/2}\|\boldsymbol\mu_h\|_{0,\Gamma}
 \qquad(\boldsymbol\mu_h\in X_h),\label{initial_assumpation}
\end{align}
then, for fixed $L>0$ and $0\le\ell<N$, there is a constant $C_{L}$ such that
\begin{align}
 \tau\sum_{j=1}^{\ell+1}\|\Psi_{p_f}^j\|_{0,f}^2
 \le C_{L}(\tau^2+h^{2k+2}).
 \label{pf_estimate0}
\end{align}
\end{lemma}

\begin{proof}
For $\boldsymbol v_f\in\mathbf{V}_{f,h}$, we choose
$\boldsymbol v_s=E_h(\boldsymbol v_f|_\Gamma)$, abbreviated as $E_h\boldsymbol v_f$.
Adding the two momentum equations in \eqref{error_equation1} and using the matching traces, we obtain
\begin{align}
b_f(\boldsymbol v_f,\Psi_{p_f}^j)
=&\rho_f(d_\tau\Psi_{\bu_f}^j+d_\tau\Phi_{\bu_f}^j-R_{\bu_f}^j,\boldsymbol v_f)_f
+\rho_s(d_\tau\Psi_{\boldsymbol\xi_s}^j+d_\tau\Phi_{\boldsymbol\xi_s}^j-R_{\boldsymbol\xi_s}^j,E_h\boldsymbol v_f)_s\nonumber\\
&+a_f(\Psi_{\bu_f}^j,\boldsymbol v_f)+a_s(\Psi_{\boldsymbol\eta_s}^j,E_h\boldsymbol v_f)
+L\dual{\Psi_{\boldsymbol\xi_s}^j-\Psi_{\bu_f}^j}{\boldsymbol v_f}{\Gamma}.\label{p_f_equation}
\end{align}
By the stability of the discrete lifting and the trace inequality,
the solid test function satisfies
\begin{align}
\|\boldsymbol v_s\|_{1,s}
=\|E_h(\boldsymbol v_f|_\Gamma)\|_{1,s}
\le C\|\boldsymbol v_f|_\Gamma\|_X
\le C\|\boldsymbol v_f\|_{1,f}.\label{the trace and lifting estimates}
 \end{align}
 Substituting $\Psi_{\boldsymbol\xi_s}^j=d_\tau\Psi_{\boldsymbol\eta_s}^j-R_{\boldsymbol\eta_{s,h}^{\pi}}^j$
into the interface term of \eqref{p_f_equation}, and applying the inf-sup condition \eqref{eq:discrete_fluid_inf_sup} and the trace and lifting estimates \eqref{the trace and lifting estimates}, then squaring the resulting inequality, multiplying by $\tau$, summing over $j=1,\ldots,\ell+1$, and using $\Psi_\omega^0=0$, Theorem~\ref{thrm4.5}, and the residual estimates in
\eqref{estimate_r1}--\eqref{estimate_r2}, we obtain
\[
\begin{aligned}
\beta_0^2\tau\sum_{j=1}^{\ell+1}\|\Psi_{p_f}^j\|_{0,f}^2\le& C_L\Big[\,\frac{2\mathbb E_h^1}{\tau}+\tau\sum_{j=2}^{\ell+1}\Big(
\rho_f\|d_\tau\Psi_{\bu_f}^j\|_{0,f}^2\\
&+\rho_s\|d_\tau\Psi_{\boldsymbol\xi_s}^j\|_{0,s}^2
+\|d_\tau\Psi_{\boldsymbol\eta_s}^j\|_s^2\Big)+\tau^2+h^{2k+2}\Big].
\end{aligned}
\]
To estimate the first-step energy, we test the momentum equations of \eqref{error_equation1} at $j=1$ with
$d_\tau\Psi_{\bu_f}^1$ and $d_\tau\Psi_{\boldsymbol\xi_s}^1$, respectively.
Since $\partial_t\boldsymbol\theta(0)=0$, the contribution from the interface update satisfies $\|\delta\boldsymbol\theta(t_1)\|_{0,\Gamma}^2/(4L\tau)=O_L(\tau^3)$. Moreover, we decompose the projection residual into its initial value and its increment.
The assumed bound \eqref{initial_assumpation} on the initial projection residual, together with
\eqref{eq:s4-projection-time-derivative}, \eqref{eq:s4-lambda-bound}, and the inverse trace inequality,
bounds the resulting contribution by
$C_L(h^{k+1}+\tau h^k)\sqrt{\mathbb E_h^1}/\tau$.
Young's inequality and the estimates for the volume residuals then yield
\begin{equation}
 \frac{\mathbb E_h^1}{\tau^2}+\tau\|d_\tau\Psi_{\bu_f}^1\|_f^2
 +\frac{\tau}{4L}\|d_\tau\Psi_{\boldsymbol\theta}^1\|_{0,\Gamma}^2
 \le C_{L}(\tau^2+h^{2k+2}).
 \label{eq:pressure-first-step}
\end{equation}

For $j\ge2$, we apply $d_\tau$ to \eqref{error_equation1} and to the kinematic relation.
Here $d_\tau R_z^j=R_{d_\tau z}^j$ and $d_\tau\boldsymbol w$ lifts $d_\tau\partial_t\boldsymbol\theta$.
With the initial energy bounded by \eqref{eq:pressure-first-step}, the energy argument of
Theorem~\ref{thrm4.5} applied to the differenced equations yields
\begin{equation}
 \max_{1\le j\le\ell+1}\Big(
 \rho_f\|d_\tau\Psi_{\bu_f}^j\|_{0,f}^2
 +\rho_s\|d_\tau\Psi_{\boldsymbol\xi_s}^j\|_{0,s}^2
 +\|d_\tau\Psi_{\boldsymbol\eta_s}^j\|_s^2\Big)
 \le C_{L}(\tau^2+h^{2k+2}).
 \label{eq:pressure-difference-energy}
\end{equation}

Substituting \eqref{eq:pressure-first-step} and \eqref{eq:pressure-difference-energy}
into the preceding pressure bound and using $(\ell+1)\tau\le T$ yields \eqref{pf_estimate0}. The proof is completed.
\end{proof}

\begin{theorem}\label{thrm4.7}
\label{eq:pressure-total-error}
Under sufficient regularity of the solution, for fixed $L>0$ and $0\le\ell<N$,
\[
 \max_{0\le j\le\ell+1}\|e_{\boldsymbol\eta_s}^j\|_s^2
 +\tau\sum_{j=1}^{\ell+1}\|e_{\bu_f}^j\|_f^2
 \le C_{L}(\tau^2+h^{2k+2}).
\]
Moreover, under the additional assumptions of Lemma~\ref{lem4.6}, the fluid pressure satisfies
\begin{align*}
\tau\sum_{j=1}^{\ell+1}\|e_{p_f}^{j}\|_{0,f}^2\le C_{L}(\tau^{2}+h^{2k+2}).
\end{align*}
\end{theorem}
Theorem~\ref{thrm4.7} follows from applying the triangle inequality to $e_\omega^{n+1}$, together with Theorem~\ref{thrm4.5} and Lemma~\ref{lem4.6}.

\section{Numerical experiments}
\label{sec:numerical-experiments}

We consider a manufactured-solution test on fixed domains and a nonlinear
moving-domain benchmark. All computations use FEniCSx, continuous
$\mathbb P_2/\mathbb P_1$ elements for fluid velocity and pressure,
and continuous $\mathbb P_2$ elements for solid displacement and velocity.

\subsection{Manufactured solution}
\label{subsec:num-manufactured}

Let $\Omega_f=(0,1)\times(0,1)$, $\Omega_s=(0,1)\times(-1,0)$,
and $\Gamma=(0,1)\times\{0\}$. Set
$\rho_f=\rho_s=\mu_f=\mu_s=\lambda_s=1$ and $T=1$.
With $a(t)=\tfrac12(1-\cos(4t))^2$ and $b(x)=\sin^2(\pi x)$, we prescribe
\begin{equation}
\begin{gathered}
 \psi=b\left[a'y(1-y)^2(1+2y)+\tfrac12 ay^2(1-y)^2\right],\\
 \bu_f=(\partial_y\psi,-\partial_x\psi),\qquad p_f=-(2a'+a)b',\\
 \boldsymbol\eta_s=(ab(1+y),0),\qquad
 \boldsymbol\xi_s=\partial_t\boldsymbol\eta_s .
\end{gathered}
\label{eq:num-exact}
\end{equation}
The body forces follow by substitution, with homogeneous initial and exterior
Dirichlet data. Since $\boldsymbol\theta=((La'-a)b,-ab')$ and
$a(0)=a'(0)=a''(0)=0$, we have $\partial_t\boldsymbol\theta(0)=0$ for every
$L>0$. The zero initial fields also give a vanishing initial projection residual.

\begin{figure}[!ht]
\centering
\includegraphics[width=0.94\linewidth]{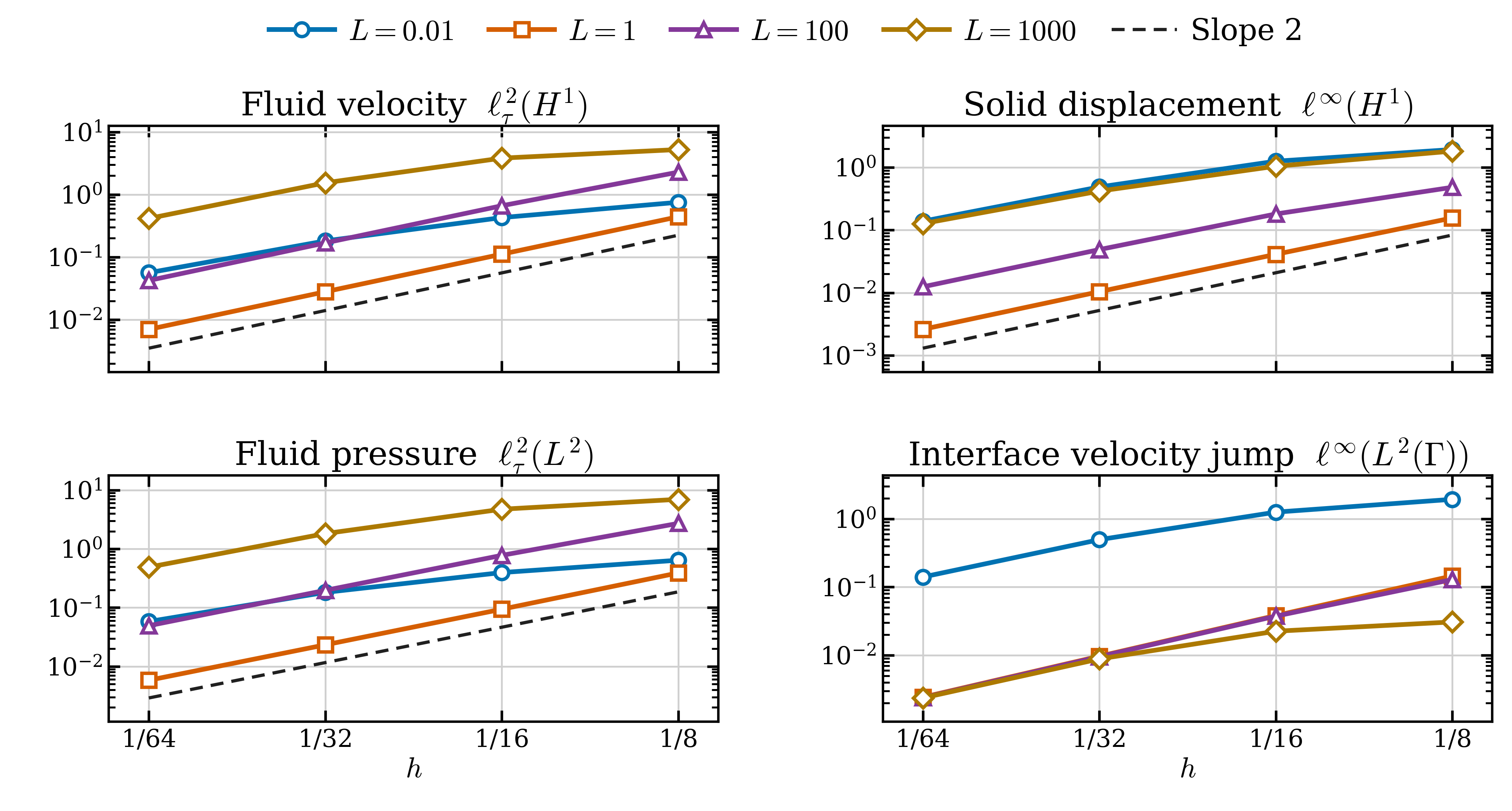}
\caption{Joint refinement with $\tau=h^2$. Dashed lines mark slope two with respect to $h$.}
\label{fig:num-compatible-h2}
\end{figure}

We split each domain into $m\times m$ squares and each square into two triangles.
For each fixed $L\in\{0.01,1,100,1000\}$, we take $h=1/m$, $m=8,16,32,64$,
and $\tau=h^2$. Figure~\ref{fig:num-compatible-h2} reports the velocity error
in $\ell^2_\tau(H^1(\Omega_f))$, displacement error in $\ell^\infty(H^1(\Omega_s))$
and full pressure error in $\ell^2_\tau(L^2(\Omega_f))$, including the mean.
Here $\|e\|_{\ell^2_\tau(X)}^2=\tau\sum_{n=1}^{N}\|e^n\|_X^2$, $N=T/\tau$.
The interface diagnostic is $\max_{1\le n\le N}
\|\bu_{f,h}^n-\boldsymbol\xi_{s,h}^n\|_{L^2(\Gamma)}$.

Figure~\ref{fig:num-compatible-h2} shows nearly second-order convergence in $h$
for $\bu_f$, $\boldsymbol\eta_s$ and $p_f$ when $L=1$ or $100$, consistent with
the $O(\tau+h^2)$ estimate of Section~4. For $L=0.01$ and $1000$, the rates
increase with refinement. The interface velocity jump decreases under refinement for each $L$
and decreases as $L$ increases on each mesh tested.

\begin{figure}[t]
\centering
\includegraphics[width=0.94\linewidth]{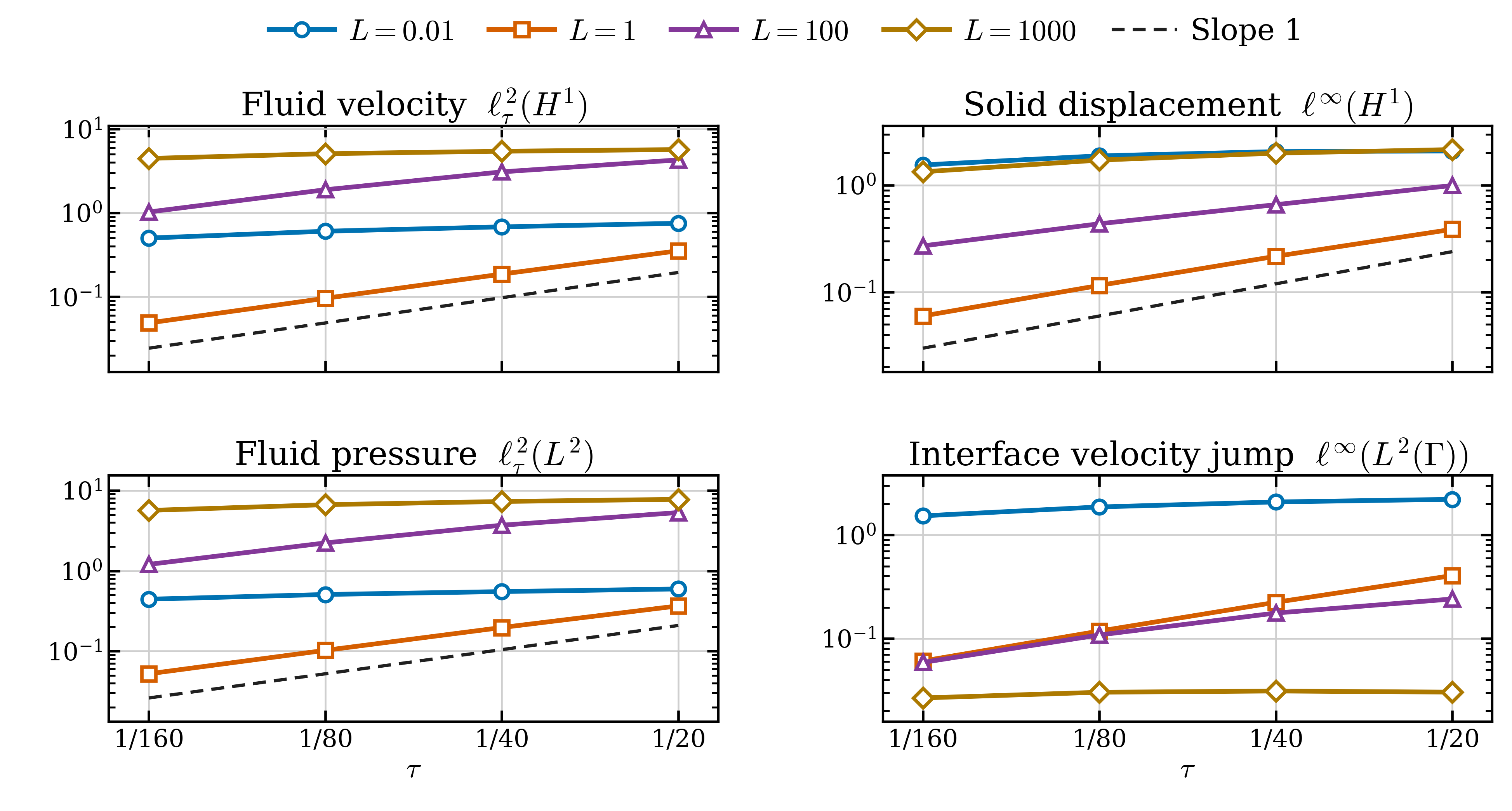}
\caption{Temporal refinement at $h=1/128$. Dashed lines mark slope one with respect to $\tau$.}
\label{fig:num-compatible-time}
\end{figure}

We next keep $h=1/128$ fixed and take $\tau=1/20,1/40,1/80,1/160$.
Figure~\ref{fig:num-compatible-time} shows the same four quantities as
functions of $\tau$. For $L=1$, all four rates approach one. 
For the other three values of $L$, the observed convergence rates for fluid
velocity, solid displacement, and fluid pressure remain below one and generally
increase as the time step is refined. As in Figure~\ref{fig:num-compatible-h2},
$L=1000$ gives the smallest interface velocity jump at every refinement level,
even though the three field errors converge more slowly than for $L=1$.

\subsection{Nonlinear FSI3 benchmark}
\label{subsec:num-fsi3}

We consider the Turek--Hron FSI3 benchmark, in which an incompressible flow
drives the oscillation of an elastic flag attached to a rigid cylinder.
The channel is $2.5\,\mathrm m$ long and $0.41\,\mathrm m$ high. The cylinder
has radius $0.05\,\mathrm m$ and is centered at $(0.2,0.2)\,\mathrm m$.
The flag is $0.02\,\mathrm m$ thick, with its root clamped to the cylinder
and its free tip initially at $A=(0.6,0.2)\,\mathrm m$.
We use the ALE Navier--Stokes equations and a plane-strain
Saint Venant--Kirchhoff solid with
\[
\rho_f=\rho_s=1000\,\mathrm{kg/m^3},\qquad \mu_f=1\,\mathrm{Pa\,s},\qquad
\mu_s=2\times10^6\,\mathrm{Pa},\qquad \lambda_s=8\times10^6\,\mathrm{Pa}.
\]
The fluid and flag start from rest. The mean speed of the parabolic inlet
profile increases from zero to $2\,\mathrm{m/s}$ over the first two seconds
with ramp factor $(1-\cos(\pi t/2))/2$ and remains constant thereafter.
We impose no slip on the channel walls and cylinder and zero traction at the outlet.

All three runs use the same matching mesh (M2), with $22\,114$ fluid and
$2\,710$ solid triangles, and the Robin coefficient
$L=2000\,\mathrm{Pa\,s/m}$ on the reference interface. At each step we extend
the predicted interface displacement $\boldsymbol\eta_h^n+\tau\boldsymbol\xi_h^n$
by a weighted Laplace solve with weight proportional to $h_K^{-3}$, solve the
fluid equations on the reference mesh using the ALE map, and then advance the
solid and update the Robin data. We compare three time steps,
$\tau=10^{-3},\,5\times10^{-4},\,2.5\times10^{-4}\,\mathrm s$, up to $T=10\,\mathrm s$.

Table~\ref{tab:num-fsi3} compares both components of the tip displacement,
the drag and lift on the cylinder and flag together, and the vertical
oscillation frequency $f_y$ with the FEATFLOW reference values~\cite{num:featflow-fsi3}.
We use the last five complete cycles, delimited by successive maxima of
$\eta_y(A,t)$. For each cycle we compute the midpoint $c=(z_{\max}+z_{\min})/2$
and amplitude $a=(z_{\max}-z_{\min})/2$ of each signal $z$, then average
$c$ and $a$ separately over the five cycles. The frequency is the reciprocal
of the mean period. The forces are evaluated from the fluid weak reaction
per unit out-of-plane length.

\begin{table}[!htbp]
\centering\small
\setlength{\tabcolsep}{4pt}
\caption{FSI3 tip displacements and forces ($c\pm a$) and vertical oscillation
frequency. Time steps are in seconds. The reference values are from FEATFLOW
at level $4+0$ with $\tau=2.5\times10^{-4}\,\mathrm s$.}
\label{tab:num-fsi3}
\begin{tabular}{@{}lrrrr@{}}
\toprule
Quantity & $\tau=10^{-3}$ & $\tau=5\times10^{-4}$ & $\tau=2.5\times10^{-4}$ & Reference \\
\midrule
$\eta_x(A)$ (mm) & $-2.539\pm 2.415$ & $-2.733\pm 2.593$ & $-2.837\pm 2.687$ & $-2.880\pm 2.720$ \\
$\eta_y(A)$ (mm) & $1.502\pm 32.713$ & $1.461\pm 34.036$ & $1.449\pm 34.695$ & $1.470\pm 34.990$ \\
Drag (N/m) & $459.291\pm 24.586$ & $459.624\pm 26.284$ & $460.080\pm 26.424$ & $460.500\pm 27.740$ \\
Lift (N/m) & $1.151\pm 148.406$ & $2.665\pm 152.494$ & $2.569\pm 154.840$ & $2.500\pm 153.910$ \\
\midrule
$f_y$ (Hz) & 5.4748 & 5.4765 & 5.4768 & 5.4600 \\
\bottomrule
\end{tabular}
\end{table}

\begin{figure}[t]
\centering
\includegraphics[width=\linewidth]{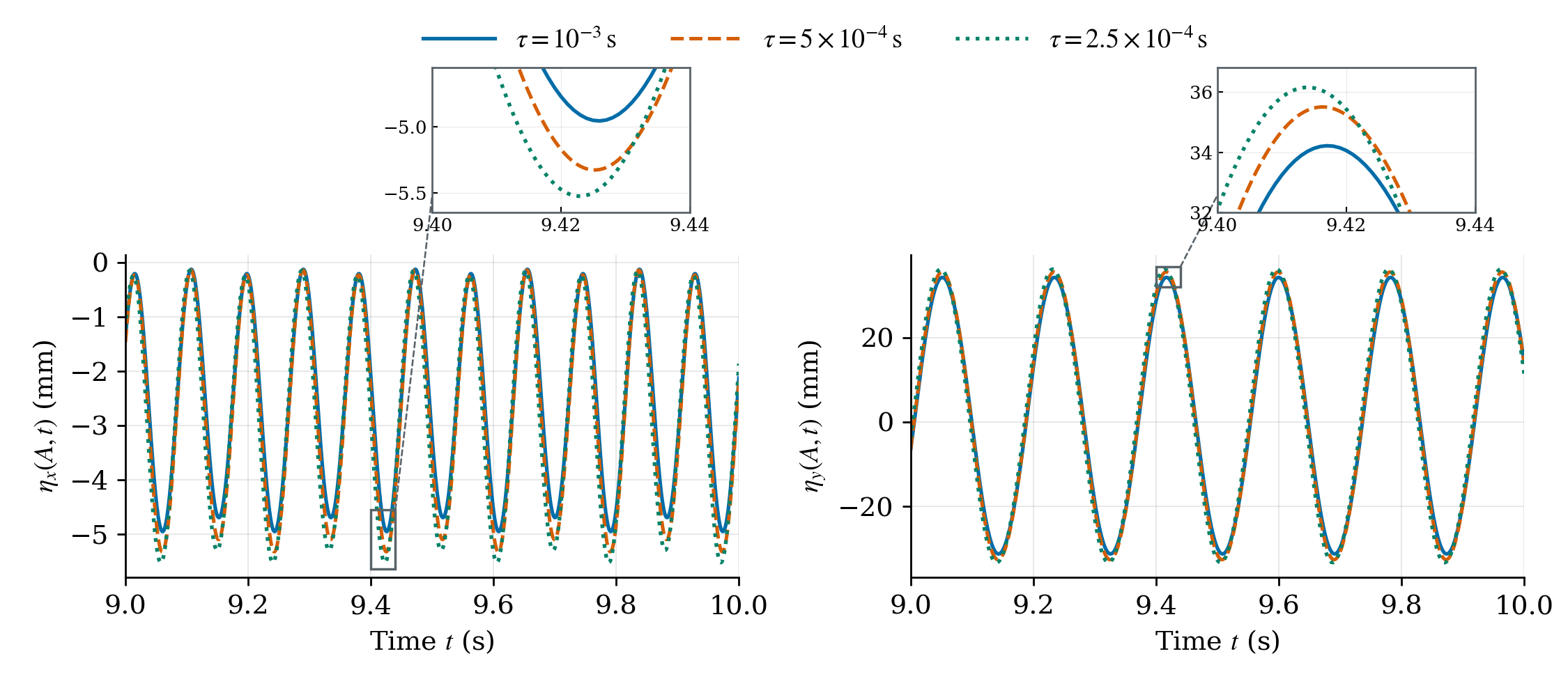}
\caption{Horizontal (left) and vertical (right) tip displacements for the
three time steps over $9\le t\le10\,\mathrm s$. Both insets enlarge
$9.40\le t\le9.44\,\mathrm s$.}
\label{fig:num-fsi3-tip}
\end{figure}

Figure~\ref{fig:num-fsi3-tip} shows the periodic tip motion over the final
second. The horizontal displacement oscillates twice per vertical cycle.
As the time step is halved, both displacement amplitudes approach the
reference values. At $\tau=2.5\times10^{-4}\,\mathrm s$, the horizontal and
vertical amplitudes are respectively $1.21\%$ and $0.84\%$ below the reference.
The lift amplitude is $0.60\%$ above the reference, while the drag amplitude
remains $4.74\%$ below it. The vertical frequency varies by less than
$0.003\,\mathrm{Hz}$ across the three runs.

\begin{figure}[!htbp]
\centering
\includegraphics[width=\linewidth]{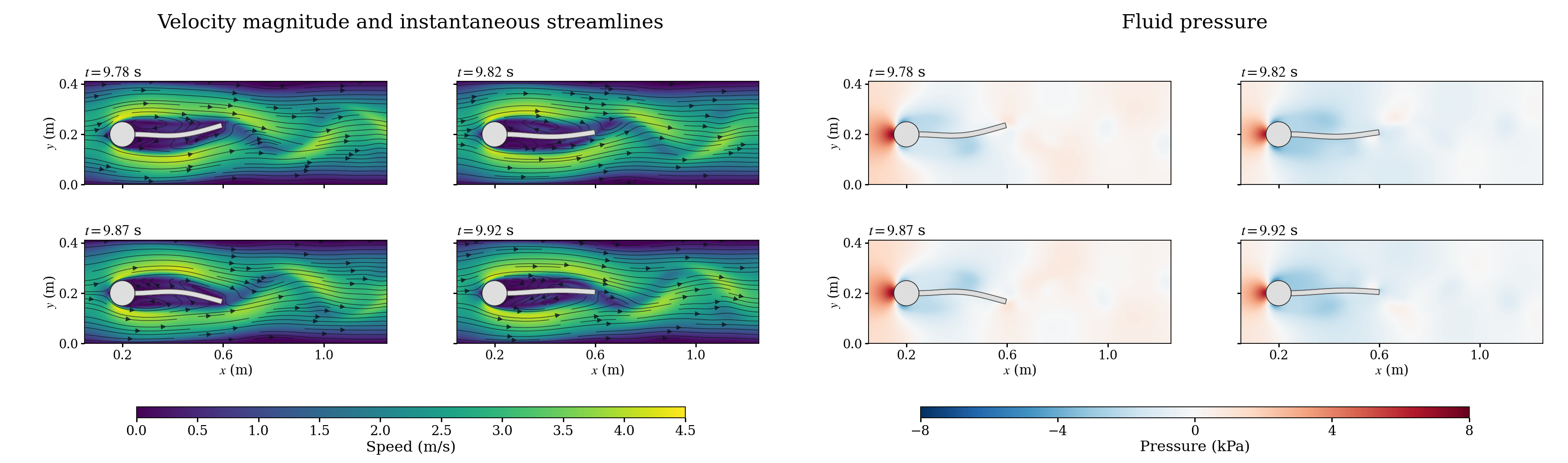}
\caption{Speed and instantaneous streamlines (left group) and fluid pressure
(right group) at $t=9.78$, $9.82$, $9.87$, and $9.92\,\mathrm s$. In each
group, time advances from left to right along each row. Each field uses
one color scale throughout the cycle.}
\label{fig:num-fsi3-flow}
\end{figure}

Figure~\ref{fig:num-fsi3-flow} follows the flow over the last complete vertical
oscillation for $\tau=2.5\times10^{-4}\,\mathrm s$. Between the upper and lower
tip positions at $t=9.78$ and $9.87\,\mathrm s$, the flag bends to the opposite
side of the channel and the low-pressure region in its wake shifts with it.

\section{Conclusion}

We have presented a Robin--Robin partitioned finite element method for nonlinear fluid--structure interaction on moving domains. An auxiliary interface variable and its discrete update allow each time step to advance the fluid and structure sequentially, with one solve for each subproblem and no interface subiterations. For the linear problem on fixed domains, we proved unconditional energy stability without a CFL-type restriction relating the time step to the mesh size. Using a coupled projection that satisfies the kinematic interface condition, we established first-order convergence in time and optimal convergence in space for the fluid velocity, pressure and structural displacement in their respective energy norms. 

The manufactured-solution experiments illustrated the optimal temporal convergence rate predicted by the analysis and the convergence rates under simultaneous refinement in time and space. We also examined the influence of the Robin parameter \(L\) on the observed convergence rates. Using the Turek--Hron FSI3 benchmark, we assessed the performance
of the method for nonlinear fluid--structure interaction on a moving domain. We reported the convergence rates observed under time-step refinement and compared the numerical results with reference data.

\section*{Statements and Declarations}

\subsection*{Funding}
X. Yue and T. Wick were partially supported by the Deutsche Forschungsgemeinschaft (DFG, German Research Foundation) under Grant No.~548064929. H. Zheng was partially supported by the NSFC under Grant No.~12471406 and the Science and Technology Commission of Shanghai Municipality under Grant No.~22DZ2229014.

\subsection*{Competing interests}
The authors declare that they have no competing interests.

\end{document}